\documentclass[10pt,letterpaper]{article}

\usepackage[utf8]{inputenc}
\usepackage[english]{babel}

\usepackage[
    textwidth=475pt,
    top=90pt,
    bottom=44pt,
    footskip=23pt
]{geometry}

\usepackage{amsmath,amssymb,amsthm,amsfonts}
\usepackage{mathtools}
\usepackage{graphicx}
\usepackage{xcolor}
\usepackage{url}
\usepackage{microtype}
\usepackage{titlesec}
\usepackage{fancyhdr}
\usepackage[bookmarks=false,hidelinks]{hyperref} 

\hypersetup{
    pdftitle={Inverse Coefficient Problem for the
    Time-Fractional Kuramoto-Sivashinsky Equation},
    pdfauthor={Zarifboy Sobirov and Hojiakbar Aminov}
}

\allowdisplaybreaks[2]
\titleformat{\section}
{\normalfont\normalsize\centering\scshape}
{\thesection.}{0.5em}{}

\titleformat{\subsection}
{\normalfont\normalsize\bfseries}
{\thesubsection.}{0.5em}{}

\titlespacing*{\section}{0pt}{14pt}{7pt}
\titlespacing*{\subsection}{0pt}{10pt}{5pt}

\theoremstyle{plain}

\newtheorem{theorem}{Theorem}[section]
\newtheorem{lemma}{Lemma}[section]
\newtheorem{proposition}{Proposition}[section]

\theoremstyle{definition}

\newtheorem{definition}{Definition}[section]

\theoremstyle{remark}

\newtheorem{remark}{Remark}[section]

\numberwithin{equation}{section}

\newcommand{\R}{\mathbb{R}}
\newcommand{\N}{\mathbb{N}}

\newcommand{\Dbeta}{\partial_{0t}^{\beta}}

\newcommand{\scnorm}[1]{\||#1\||}

\renewenvironment{abstract}
{
    \par
    \normalfont\normalsize
    \indent\textbf{Abstract.}\enspace
    \ignorespaces
}
{
    \par
}

\title{Inverse Coefficient Problem for the
Time-Fractional Kuramoto--Sivashinsky Equation}

\author{%
\begin{minipage}[t]{0.49\textwidth}
    \raggedright
    \small
    \textbf{Sobirov Zarifboy}\\
    V.I. Romanovskiy Institute of Mathematics,\\
    Uzbekistan Academy of Sciences,\\
    National University of Uzbekistan,\\
    Tashkent, Uzbekistan\\
    \href{mailto:z.sobirov@nuu.uz}
    {z.sobirov@nuu.uz}
\end{minipage}%
\hfill
\begin{minipage}[t]{0.43\textwidth}
    \raggedright
    \small
    \textbf{Aminov Hojiakbar}\\
    National University of Uzbekistan,\\
    Tashkent, Uzbekistan\\
    \href{mailto:aminov03h@gmail.com}
    {aminov03h@gmail.com}
\end{minipage}%
}

\date{}

\makeatletter

\renewcommand{\maketitle}{%
    \par
    \begingroup
        \centering
        \large\bfseries
        \MakeUppercase{\@title}\par
    \endgroup

    \vspace{16pt}

    \noindent
    \hspace*{0.04\textwidth}%
    \@author
    \hspace*{0.04\textwidth}%

    \par
    \vspace{22pt}
}

\renewcommand{\@biblabel}[1]{#1.}

\makeatother
\begin{document}
\maketitle
\thispagestyle{plain}
\begin{abstract}
In this paper, we investigate an inverse coefficient problem
for a linear generalized time-fractional Kuramoto--Sivashinsky equation. The primary objective is to simultaneously determine the unknown time-dependent potential coefficient $q(t)$ and the solution $u(x,t)$ from an integral overdetermination condition. The problem is formulated in the rapidly decreasing Schwartz space $S(\mathbb{R})$ with respect to the spatial variable. By reducing the inverse problem and employing the method of successive approximations alongside properties of the Caputo fractional derivative, the two-parameter Mittag-Leffler function, and fractional Gronwall-type inequalities, we establish the local-in-time existence, uniqueness, and continuous dependence (stability) of the solution on the given data. Furthermore, a blow-up example is provided to demonstrate that, under the given assumptions, the solution cannot always be continued globally.
\end{abstract}
\label{firstpage}

\section{Introduction}
In recent decades, fractional differential equations have attracted considerable interest due to their applications in modeling anomalous diffusion, viscoelasticity, heat conduction, and various physical processes involving memory effects (see \cite{1,2,8,9,Rudolf}). Along with the study of direct problems for fractional differential equations, considerable attention has been devoted to inverse problems of determining unknown coefficients and source terms from additional observations (see \cite{Miller2013,JinRundell2015,Fujishiro2016,Mamanazarov}).

The Kuramoto--Sivashinsky (KS) equation is an important fourth-order evolution equation arising in the study of flame front propagation, instabilities in reaction--diffusion systems, and thin fluid films \cite{Kuramoto1978,Sivashinsky1977}. Various generalizations of this equation, including those involving fractional derivatives, have been investigated in the literature. In \cite{Tawhari2025}, approximate analytical solutions of the time-fractional nonlinear KS equation were studied. Recently, Ashurov, Sobirov, and Norkulova \cite{10} investigated the solvability of the Cauchy problem for the time-fractional generalized Kuramoto--Sivashinsky equation in the Schwartz space.

Inverse problems for the classical Kuramoto--Sivashinsky equation have been studied by several authors (see \cite{Durdiev2023,Baudouin2013,Guzman2013,Gajardo2021,Cao2023KS}). In these works, problems of determining unknown coefficients and source terms under various additional conditions were considered, and uniqueness, stability, and numerical reconstruction results were obtained. The problems of recovering time-dependent coefficients in fourth-order evolution equations from integral observations were investigated in \cite{Cao2023Fourth}.

Inverse coefficient problems for time-fractional diffusion equations have also been investigated (see \cite{Miller2013,JinRundell2015,Fujishiro2016,DurdievJumaev2023}). The recovery of time-dependent coefficients in fractional
diffusion equations was studied in
\cite{Ashurov,DurdievJumaev2023,RahmonovBozorov2022,DurdievRahmonov2025}.
A related inverse source problem for a subdiffusion equation
with time-dependent coefficients was considered in \cite{Husanov2026}.

In the present paper, we investigate the inverse problem of determining a time-dependent potential coefficient in the generalized time-fractional Kuramoto--Sivashinsky equation on the real line with an initial condition and a weighted integral overdetermination condition. Using the method of successive approximations and fractional Gronwall-type inequalities, we establish local existence in the Schwartz space, uniqueness on every common interval of existence, and a conditional stability estimate. Moreover, we construct an example of finite-time blow-up.


We consider the following inverse problem:
\begin{equation}\label{eq:main}
\Dbeta u(x,t) + a^2 \frac{\partial^4 u(x,t)}{\partial x^4} + b(t) \frac{\partial^3 u(x,t)}{\partial x^3} + c(t) \frac{\partial^2 u(x,t)}{\partial x^2} + d(t) \frac{\partial u(x,t)}{\partial x} + q(t) u(x,t) = h(x,t),\quad x \in \mathbb{R}, 0 < t \le T.
\end{equation}
with the initial condition
\begin{equation}\label{eq:initial}
u(x,0) = \varphi(x), \quad x \in \mathbb{R},
\end{equation}
and the integral overdetermination condition
\begin{equation}\label{eq:integral}
\int_{-\infty}^{+\infty} \eta(x) u(x,t) \, dx = \psi(t), \quad 0 < t \le T.
\end{equation}

Here $0 < \beta < 1$, $a > 0$ is a constant, $b(t), c(t), d(t)$ are given continuous functions on $[0,T]$, $q(t)$ is the unknown time-dependent coefficient, $h(x,t)$ is a given source function, $\varphi(x) \in S(\mathbb{R})$ is the initial condition, $\eta(x) \in L^2(\mathbb{R})$ is a given weight function and $\psi(t) \in C[0,T]$ with $\psi(t) \neq 0$ is the given measurement data.

For $0<\beta<1$, an operator defined by
\begin{equation*}\label{eq:regularized_caputo}
\partial_{0t}^{\beta}g(t)
=
\frac{d}{dt}I_{0t}^{1-\beta}
\bigl(g(t)-g(0)\bigr)
=
\frac{1}{\Gamma(1-\beta)}
\frac{d}{dt}
\int_0^t
\frac{g(\xi)-g(0)}{(t-\xi)^\beta}\,d\xi,
\qquad t>0,
\end{equation*}
is called the regularized Caputo fractional derivative,
also known as the Dzherbashyan--Caputo
fractional derivative \cite{Dzherbashian1966}.
Moreover, if $\partial_{0t}^{\beta}g(t) \in C[0,T]$ then
$g(t)-g(0)=I_{0t}^{\beta}\partial_{0t}^{\beta}g(t)$.

The objective is to find the pair $(u(x,t), q(t))$ satisfying \eqref{eq:main}--\eqref{eq:integral}.

\section{Preliminaries}

\subsection{Schwartz Space}

\begin{definition}
The Schwartz space $S(\mathbb{R})$ is the set of all $C^\infty(\mathbb{R})$ functions such that for every $k,n \in \N \cup \{0\}$,
\begin{equation}\label{sch}
\sup_{x \in \mathbb{R}} |x|^k \left| \frac{d^n g(x)}{dx^n} \right| < \infty.
\end{equation}
\end{definition}

For $v\in S(\mathbb{R})$, we introduce the semi-norms
$$p_{m,s}(v)=\left(\int_{\mathbb{R}}|v^{(m)}(x)|^2 dx
+\int_{\mathbb{R}}(1+x^2)^s|v(x)|^2 dx\right)^{1/2},$$
where $m,s\in\mathbb{N}\cup\{0\}$.

To establish the equivalence with the topology generated by
the separate weighted and derivative semi-norms, we use the following
lemma, which is a special case of Lin's inequality \cite{Lin1986}
(see also Theorem 1.2 in \cite{DuarteSilva2023}).

\begin{lemma}\label{Lemm_yakupov}
Let $m,k,N\in\mathbb{N}$, $N\geq k(m+1)$ and
$u\in S(\mathbb{R})$. Then
\begin{equation}\label{lem25}
\int_{\mathbb{R}} x^{2m}|u^{(k)}|^2 dx
\leq C(m,k,N)
\left(\int_{\mathbb{R}} x^{2m+2}|u|^2 dx\right)^{1-\theta}
\left(\int_{\mathbb{R}} |u^{(N)}|^2 dx\right)^\theta,
\end{equation}
where $\theta=\frac{k+1}{N+m+1}$.
\end{lemma}

Weighted interpolation inequalities of this type were also considered
in \cite{Yakupov1975}.

\begin{lemma}\label{lem:schwartz_topology}
The topologies on $S(\mathbb{R})$ generated by the semi-norms
\eqref{sch} and $p_{m,s}$, $m,s\in\mathbb{N}\cup\{0\}$, are equivalent.
\end{lemma}

\begin{proof}
Since $\int_{\mathbb{R}}(1+x^2)^{-1} dx<\infty$, each
semi-norm $p_{m,s}$,  is continuous in the topology generated
by \eqref{sch}.

Conversely, by Lemma \ref{Lemm_yakupov} and Young's inequality,
for $m,s\in\mathbb{N}$ and $N\geq m(s+1)$ we have
$$\int_{\mathbb{R}}x^{2s}|v^{(m)}(x)|^2 dx
\leq C(m,s,N)p_{N,s+1}^2(v).$$
The cases $m=0$ or $s=0$ follow directly from the definition
of $p_{m,s}$.

On the other hand, since $v\in S(\mathbb{R})$, we have
$$\sup_{x\in\mathbb{R}}|x^s v^{(m)}(x)|^2
\leq 2\|x^s v^{(m)}\|\|(x^s v^{(m)})'\|,$$
where $\|\cdot\|$ denotes the norm in $L^2(\mathbb{R})$.
Using the preceding estimate and the product rule, we conclude
that each semi-norm \eqref{sch} is continuous in the topology
generated by $p_{m,s}$.
\end{proof}

We define the space $SC(T)=C([0,T];S(\mathbb{R}))$ endowed
with the topology of uniform convergence in $S(\mathbb{R})$.
Following \cite{Yakupov1975}, we introduce the space
$SC_\beta(T)=\{u\in SC(T):\partial_{0t}^\beta u\in SC(T)\}$,
where convergence means convergence of both $u$ and
$\partial_{0t}^\beta u$ in $SC(T)$.

By Lemma \ref{lem:schwartz_topology}, the topology of
$SC_\beta(T)$ is generated by the semi-norms
\begin{equation}\label{yarim norma}
|||u|||_{m,j,s}^2=\sup_{0\leq t\leq T}\left[
\int_{\mathbb{R}}\left|\frac{\partial^m}{\partial x^m}
\partial_{0t}^{j\beta}u(x,t)\right|^2 dx
+\int_{\mathbb{R}}(1+x^2)^s|\partial_{0t}^{j\beta}u(x,t)|^2 dx\right],
\end{equation}
where $s,m\in\mathbb{N}\cup\{0\}$ and $j\in\{0,1\}$.
Here $\partial_{0t}^{0}u=u$.

\begin{definition}\cite{Elias}
Let $f\in L^{1}(\mathbb{R})$. The Fourier transform of $f$ is defined by
\[
\widehat{f}(\lambda)
\equiv \mathcal{F}[f](\lambda)
:=
\frac{1}{\sqrt{2\pi}}
\int_{-\infty}^{+\infty}
f(x)e^{-i\lambda x}\,dx.
\]
The inverse Fourier transform is given by
\[
f(x)
\equiv
\mathcal{F}^{-1}[\widehat{f}](x)
:=
\frac{1}{\sqrt{2\pi}}
\int_{-\infty}^{+\infty}
\widehat{f}(\lambda)e^{i\lambda x}\,d\lambda,
\]
whenever the integral on the right-hand side is well defined.
Here, $x$ denotes the spatial variable, while $\lambda$ represents
the corresponding Fourier variable.
\end{definition}

\begin{theorem}\label{foure}(\cite{Elias},p.137)
The Fourier transform $\mathcal{F}$ and its inverse
$\mathcal{F}^{-1}$ preserve the Schwartz space $\mathcal{S}(\mathbb{R})$.
More precisely, both operators map $\mathcal{S}(\mathbb{R})$ onto itself
and are one-to-one, linear, and continuous.
\end{theorem}

\subsection{Mittag-Leffler function}

\begin{definition}\label{def:mittag_leffler}
For $\alpha>0$ and $\beta\in\mathbb{R}$,
the two-parameter Mittag--Leffler function is
introduced by the following power series
\cite{2,Rudolf}:
\begin{equation}\label{eq:mittag_series}
E_{\alpha,\beta}(z)
=\sum_{k=0}^{\infty}
\frac{z^k}{\Gamma(\alpha k+\beta)},
\qquad z\in\mathbb{C}.
\end{equation}
In the particular case $\beta=1$, this function
reduces to the classical one-parameter
Mittag--Leffler function, denoted by
$E_{\alpha}(z):=E_{\alpha,1}(z)$.
\end{definition}

For each nonnegative integer $m$, we use the
notation
\[
E_{\alpha,\beta}^{(m)}(z)
:=\frac{d^m}{dz^m}E_{\alpha,\beta}(z)
\]
for the $m$th derivative of the Mittag--Leffler
function with respect to its argument.
Differentiating the series
\eqref{eq:mittag_series} term by term yields
the representation \cite{Biolek2025}
\begin{equation}\label{eq:mittag_derivative}
E_{\alpha,\beta}^{(m)}(z)
=\sum_{j=0}^{\infty}
\frac{(j+m)!}{j!}
\frac{z^j}{\Gamma(\alpha(j+m)+\beta)}.
\end{equation}

Further properties and estimates for the
Mittag--Leffler function and its derivatives
can be found in \cite{Rudolf,Biolek2025}.

\begin{theorem}(\cite{Rudolf},p.58, \cite{Haubold}) \label{thmrudolf} (see \cite{2}, Theorem 1.6, p. 35, and
\cite{Biolek2025}, Propositions 4 and 6).
Let $0<\alpha<2$, $\beta\in\mathbb{R}$,
and $m=0,1,2,\ldots$. Suppose that $\mu$ satisfies
\[
\frac{\pi\alpha}{2}<\mu<\min\{\pi,\pi\alpha\}.
\]
Then, for some constant $C=C(\alpha,\beta,m,\mu)>0$,
the following estimate holds:
\begin{equation}
\left|E_{\alpha,\beta}^{(m)}(z)\right|
\leq \frac{C}{1+|z|^{m+1}},
\qquad \mu\leq|\arg z|\leq\pi.
\end{equation}
\end{theorem}

\subsection{Auxiliary Inequalities}

The following lemma follows from
Theorem 2.4 of Zacher \cite{Zacher2012}.

\begin{lemma}\label{LemmAli}
Let $H$ be a real Hilbert space, $0<\beta<1$, and $T>0$.
Suppose that $v,w\in C([0,T];H)$ and $v_0\in H$ satisfy
$$
v-v_0=I_{0t}^{\beta}w.
$$
Then $\Dbeta\|v(t)\|_H^2\in C[0,T]$ and the following
inequality holds for all $t\in[0,T]$:
\begin{equation}\label{Alikhanov}
\left(v(t),\partial_{0t}^{\beta}v(t)\right)_H
\geq\frac{1}{2}\partial_{0t}^{\beta}\|v(t)\|_H^2.
\end{equation}
Here $(\cdot,\cdot)_H$ and $\|\cdot\|_H$ denote
the inner product and the norm in $H$, respectively.
\end{lemma}

\begin{proof}
Clearly, $v(0)=v_0$ and $\Dbeta v=w$.
Choose smooth functions $w_j$ converging uniformly to $w$
on $[0,T]$ and put $v_j=v_0+I_{0t}^{\beta}w_j$.
For $t>0$, integration by parts yields
$$
\begin{aligned}
\Dbeta\|v_j(t)\|_H^2
={}&2(v_j(t),w_j(t))_H
-\frac{\|v_j(t)-v_0\|_H^2}{\Gamma(1-\beta)t^\beta}\\
&-\frac{\beta}{\Gamma(1-\beta)}
\int_0^t\frac{\|v_j(t)-v_j(\tau)\|_H^2}
{(t-\tau)^{1+\beta}}\,d\tau.
\end{aligned}
$$
Since $I_{0t}^{\beta}$ is a bounded operator from
$C([0,T];H)$ to $C^\beta([0,T];H)$, we have
$v_j\to v$ in $C^\beta([0,T];H)$. The last two terms on the right-hand side are $O(t^\beta)$
uniformly in $j$ as $t\to0+$ and hence extend continuously
by zero at $t=0$. 
Consequently, the right-hand side converges uniformly
on $[0,T]$ to a continuous function $g(t)$.

Passing to the limit in the identity
$$
\|v_j(t)\|_H^2-\|v_0\|_H^2
=I_{0t}^{\beta}\Dbeta\|v_j(t)\|_H^2,
$$
we obtain
$\|v(t)\|_H^2-\|v_0\|_H^2=I_{0t}^{\beta}g(t)$.
Hence, $\Dbeta\|v(t)\|_H^2=g(t)\in C[0,T]$.
Moreover, passing to the limit in the first identity
and using the nonnegativity of the two subtracted terms
yields \eqref{Alikhanov}.
\end{proof}



\begin{lemma}\label{GRONWALL}\cite{liu}
Let $0<\beta<1$, $y,f\in C[0,T]$
be nonnegative functions, and let $c_1\ge0$. If
\[
y(t)\leq y(0)+I_{0t}^{\beta}
(c_1y+f)(t),
\]
then
\[
y(t)\leq y(0)E_{\beta}(c_1t^{\beta})
+\Gamma(\beta)E_{\beta,\beta}(c_1t^{\beta})
I_{0t}^{\beta}f(t).
\]
\end{lemma}
\begin{lemma}\label{yangi lemma1} \cite{10}
Let $g_i(t),i=0,1,2,...,n$, $t\geq 0$ be a sequence of continuous functions satisfying the inequality
$$g_i(t)\leq a+bI_{0t}^\beta g_{i-1}({t}), \quad i=1,2,...,n, $$
where $a\geq 0,b\geq 0, 0<\beta\leq 1,$ and $I_{0t}^\beta$ denotes the Riemann-Liouville fractional integral of order $\beta$. Then for all $n\in \mathbb{N}$, the following estimate holds
\begin{equation}\label{yangi lemma}
g_n (t)\leq a\sum_{i=0}^{n-1} \frac{b^i t^{i\beta}}{\Gamma(i\beta +1)}+b^n I_{0t}^{n\beta} g_0 (t).
\end{equation}
\end{lemma}

\section{Direct Problem}\label{sec:forward_problem}

In this section, $b,c,d,q\in C[0,T]$ are given functions,
$h\in SC(T)$, and $\varphi\in S(\mathbb R)$. We consider the
following Cauchy problem:
\begin{equation}\label{eq:direct_problem}
\Dbeta u+a^2\partial_x^4u+b(t)\partial_x^3u+c(t)\partial_x^2u
+d(t)\partial_xu+q(t)u=h(x,t),\qquad u(x,0)=\varphi(x).
\end{equation}

\begin{theorem}\label{to'g'ri masala}
Let $b,c,d,q\in C[0,T]$, $\varphi\in S(\mathbb R)$,
and $h\in SC(T)$. Then the problem
\eqref{eq:direct_problem} has a unique solution
$u\in SC_\beta(T)$. 
\end{theorem}

\begin{proof}
\textit{Existence.} We use the Fourier transform in the spatial variable, with the normalization (see \cite{Elias})
\begin{equation}
\hat u(\lambda,t)=\frac{1}{\sqrt{2\pi}}\int_{-\infty}^\infty u(x,t)e^{-i\lambda x}dx.
\end{equation}
The Fourier transform and its inverse are continuous automorphisms of $S(\R)$. The transformed equation is
\begin{equation}\label{eq:fourier}
\Dbeta\widehat u+P(\lambda,t)\widehat u=\widehat h,\qquad \widehat u(\lambda,0)=\widehat\varphi(\lambda),
\end{equation}
where $P(\lambda,t)=a^2\lambda^4+Q(\lambda,t)$ and
\begin{equation}\label{eq:Q_bound}
Q(\lambda,t)=-ib(t)\lambda^3-c(t)\lambda^2+id(t)\lambda+q(t),\qquad
|Q(\lambda,t)|\le M_0(1+|\lambda|^3).
\end{equation}

with $M_0 = \max_{t\in[0,T]}(|b(t)| + |c(t)| + |d(t)| + |q(t)|)$.

We define the principal asymptotic part $\hat u_{\text{as}}(\lambda,t)$ as the solution to the homogeneous constant-coefficient model:
\begin{equation}\label{eq:as}
\begin{cases}
\Dbeta \hat u_{\text{as}}(\lambda,t) + a^2\lambda^4 \hat u_{\text{as}}(\lambda,t) = 0, & t>0,\\
\hat u_{\text{as}}(\lambda,0) = \hat\phi(\lambda).
\end{cases}
\end{equation}
According to the standard theory of linear fractional differential equations \cite{1, 2}, the unique solution of \eqref{eq:as} is expressed in closed form via the one-parameter Mittag-Leffler function:
\begin{equation}\label{eq:uas_explicit}
\hat u_{\text{as}}(\lambda,t) = \hat\phi(\lambda) E_{\beta,1}\big(-a^2\lambda^4 t^\beta\big).
\end{equation}

By applying the chain rule, we obtain:
\begin{equation}
\frac{\partial}{\partial\lambda} E_{\beta,1}(-a^2\lambda^4 t^\beta) = E_{\beta,1}'(-a^2\lambda^4 t^\beta) \cdot (-4a^2\lambda^3 t^\beta).
\end{equation}
Applying Theorem \ref{thmrudolf} and taking into
account that $\widehat{\varphi},
\widehat{\varphi}'\in S(\mathbb{R})$, we obtain
\begin{equation}
\begin{aligned}
\left|\frac{\partial\widehat{u}_{as}(\lambda,t)}
{\partial\lambda}\right|
&\leq C|\widehat{\varphi}'(\lambda)|
+\frac{4Ca^2|\lambda|^3t^\beta
|\widehat{\varphi}(\lambda)|}
{(1+a^2\lambda^4t^\beta)^2}\\
&\leq C_N(1+|\lambda|)^{-N},
\qquad N\in\mathbb{N},
\end{aligned}
\end{equation}
where $C_N>0$ is independent of $\lambda\in\mathbb{R}$
and $t\in[0,T]$.

By induction, for any $k\in\mathbb{N}$, $t\in[0,T]$ the higher-order derivatives satisfy:
\begin{equation}\label{eq:3.13}
\left|\frac{\partial^k}{\partial\lambda^k} E_{\beta,1}(-a^2\lambda^4 t^\beta)\right| \le \frac{C_k}{1+|\lambda|^{k}}.
\end{equation}
Since $\hat\phi\in S(\mathbb{R})$, it satisfies $|\hat\phi(\lambda)|\le C_N(1+|\lambda|)^{-N}$ for arbitrary $N \in \mathbb{N}$. Thus,
\begin{equation}\label{eq:3.14}
\left|\hat\phi(\lambda)\frac{\partial^k}{\partial\lambda^k} E_{\beta,1}(-a^2\lambda^4 t^\beta)\right| \le C_{N,k} (1+|\lambda|)^{-N-k}.
\end{equation}
Consequently, $\widehat{u}_{as}(\cdot,t)
\in S(\mathbb{R})$ for every $t\in[0,T]$.
We decompose the full Fourier transform solution as:
\begin{equation}\label{eq:u_decomposition}
\hat u(\lambda,t) = \hat u_{\text{as}}(\lambda,t) + r(\lambda,t),
\end{equation}
where $r(\lambda,t)$ represents the perturbation remainder. Substituting this split into \eqref{eq:fourier} and taking into account that $\hat u_{\text{as}}$ satisfies \eqref{eq:as}, we find that $r(\lambda,t)$ satisfies:
\begin{equation}\label{eq:rem_de}
\begin{cases}
\Dbeta r(\lambda,t) + a^2\lambda^4 r(\lambda,t) = \hat h(\lambda,t) - Q(\lambda,t)\hat u_{\text{as}}(\lambda,t) - Q(\lambda,t)r(\lambda,t), & t \in (0,T],\\
r(\lambda,0) = 0,
\end{cases}
\end{equation}
Using the fractional variation of parameters formula \cite{1}, problem \eqref{eq:rem_de} is equivalent to the linear Volterra integral equation of the second kind:
\begin{equation}\label{eq:volterra_r}
r(\lambda,t) = \int_0^t (t-\tau)^{\beta-1} E_{\beta,\beta}\big(-a^2\lambda^4(t-\tau)^\beta\big) \Big[ \hat h(\lambda,\tau) - Q(\lambda,\tau)\hat u_{\text{as}}(\lambda,\tau) - Q(\lambda,\tau) r(\lambda,\tau) \Big] d\tau.
\end{equation}
For each fixed $\lambda \in \mathbb{R}$, equation \eqref{eq:volterra_r} has a weakly singular kernel. Since $E_{\beta,\beta}$ is continuous and bounded on the negative real line, standard Picard iteration in the weighted Banach space $C[0,T]$ ensures the existence of a unique continuous solution $r(\lambda,\cdot) \in C[0,T]$ for every $\lambda\in\mathbb{R}$.
We now derive the uniform high-frequency decay estimates for $r(\lambda,t)$.

\begin{lemma}\label{lem:kernel_int}
Let $a>0$ and $0<\beta<1$. For any $\lambda \ne 0$ and $t \in [0,T]$, the following integral estimate holds:
\begin{equation}\label{eq:kernel_log}
\int_0^t (t-\tau)^{\beta-1} \left| E_{\beta,\beta}\big(-a^2\lambda^4(t-\tau)^\beta\big) \right| d\tau \le \frac{C}{\beta a^2 \lambda^4} \ln\big(1 + a^2\lambda^4 t^\beta\big).
\end{equation}
\end{lemma}

\begin{proof}
Applying the bound $|E_{\beta,\beta}(-y)| \le \frac{C}{1+y}$ from Theorem \ref{thmrudolf} with $y = a^2\lambda^4 (t-\tau)^\beta$:
\begin{equation}
J := \int_0^t (t-\tau)^{\beta-1} \left| E_{\beta,\beta}\big(-a^2\lambda^4(t-\tau)^\beta\big) \right| d\tau \le C \int_0^t \frac{(t-\tau)^{\beta-1}}{1 + a^2\lambda^4 (t-\tau)^\beta} d\tau.
\end{equation}
Making the change of variable $s = a^2\lambda^4 (t-\tau)^\beta$, we calculate $ds = -\beta a^2\lambda^4 (t-\tau)^{\beta-1} d\tau$:
\begin{equation}
J \le \frac{C}{\beta a^2\lambda^4} \int_0^{a^2\lambda^4 t^\beta} \frac{ds}{1+s} = \frac{C}{\beta a^2\lambda^4} \ln\big(1 + a^2\lambda^4 t^\beta\big).
\end{equation}
This completes the proof.
\end{proof}
\begin{lemma}\label{lem:r_decay}
For any $N \in \mathbb{N}_0 \ (\mathbb{N}_0=\mathbb{N} \cup \{0\})$ and $m \in \mathbb{N}_0$, the remainder $r(\lambda,t)$ satisfies the asymptotic decay estimate:
\begin{equation}\label{eq:r_asymp}
\sup_{t\in[0,T]} \left| \partial_\lambda^mr(\lambda,t) \right| \le C_{N,m} (1+|\lambda|)^{-N}, \quad \forall \lambda \in \mathbb{R}.
\end{equation}
\end{lemma}

\begin{proof}
First, consider $m=0$. From the definition  \eqref{eq:Q_bound}, and \eqref{eq:uas_explicit}:
\begin{equation}
|\hat h(\lambda,\tau) - Q(\lambda,\tau)\hat u_{\text{as}}(\lambda,\tau)| \le |\hat h(\lambda,\tau)| + M_0(|\lambda|^3+1)|\hat\phi(\lambda)| \cdot \frac{C}{1+a^2\lambda^4 \tau^\beta}.
\end{equation}
Since $\hat\phi\in S(\mathbb R)$ and
$\hat h\in C([0,T];S(\mathbb R))$, the Schwartz seminorms of
$\hat h(\cdot,\tau)$ are bounded uniformly for $\tau\in[0,T]$.
Thus, for every $K>0$, there is a constant $M_K>0$, independent of
$\lambda$ and $\tau$, such that
\begin{equation}
\sup_{\tau\in[0,T]} |\hat h(\lambda,\tau) - Q(\lambda,\tau)\hat u_{\text{as}}(\lambda,\tau)| \le M_K (1+|\lambda|)^{-K}.
\end{equation}
From \eqref{eq:volterra_r}, taking the supremum norm $\|r(\lambda,\cdot)\|_t = \sup_{s\in[0,t]} |r(\lambda,s)|$, we obtain:
\begin{align}\label{eq:3.24}
|r(\lambda,t)| &\le \int_0^t \frac{C(t-\tau)^{\beta-1}}{1+a^2\lambda^4(t-\tau)^\beta} \Big[ |\hat h(\lambda,\tau) - Q(\lambda,\tau)\hat u_{\text{as}}(\lambda,\tau)| + M_0(|\lambda|^3+1)|r(\lambda,\tau)| \Big] d\tau \nonumber\\
&\le M_K (1+|\lambda|)^{-K} \frac{C \ln(1+a^2\lambda^4 t^\beta)}{\beta a^2\lambda^4} + C M_0 (|\lambda|^3+1) \int_0^t \frac{(t-\tau)^{\beta-1}}{1+a^2\lambda^4(t-\tau)^\beta} |r(\lambda,\tau)| d\tau.
\end{align}
For large $|\lambda| > 2$, we observe that
\begin{equation}\label{eq:3.25}
\frac{C \ln(1+a^2\lambda^4 t^\beta)}{\beta a^2\lambda^4} \le \frac{C_T \ln|\lambda|}{|\lambda|^4},
\end{equation}

Taking the supremum over $[0,t]$ in \eqref{eq:3.24} and using
\eqref{eq:3.25}, we obtain
\[
\begin{aligned}
\|r(\lambda,\cdot)\|_t\leq M_K(1+|\lambda|)^{-K}
\frac{C_T\ln|\lambda|}{|\lambda|^4}+
\frac{C_TM_0(|\lambda|^3+1)\ln|\lambda|}
{|\lambda|^4}
\|r(\lambda,\cdot)\|_t.
\end{aligned}
\]

Since
\[
\lim_{|\lambda|\to\infty}
\frac{C_TM_0(|\lambda|^3+1)\ln|\lambda|}
{|\lambda|^4}=0,
\]
there exists $\lambda_0>2$ such that for all
$|\lambda|\geq\lambda_0$,
\begin{equation} \label{eq:volterra_contraction}
\frac{C_TM_0(|\lambda|^3+1)\ln|\lambda|}
{|\lambda|^4}\leq\frac{1}{2}.
\end{equation}

Consequently,
\[
\begin{aligned}
\|r(\lambda,\cdot)\|_t\leq M_K(1+|\lambda|)^{-K}
\frac{C_T\ln|\lambda|}{|\lambda|^4}+\frac{1}{2}\|r(\lambda,\cdot)\|_t.
\end{aligned}
\]

Hence,
\begin{equation}
\begin{aligned}\label{eq:3.27}
|r(\lambda,t)|\leq\|r(\lambda,\cdot)\|_t\leq 2M_K(1+|\lambda|)^{-K}
\frac{C_T\ln|\lambda|}{|\lambda|^4}\leq\widetilde{M}_K(1+|\lambda|)^{-K-1}.
\end{aligned}
\end{equation}

For $|\lambda|\leq\lambda_0$, the uniform boundedness
of $r(\lambda,t)$ follows from \eqref{eq:volterra_r} and Lemma \ref{GRONWALL}.
Thus, by increasing the constant $\widetilde{M}_K$,
the last inequality in \eqref{eq:3.27} holds for all $\lambda\in\mathbb{R}$
and $t\in[0,T]$, where $\widetilde{M}_K$ is independent
of $\lambda$ and $t$.

Since $K$ was arbitrarily chosen, $r(\lambda,t)$ decays
faster than any inverse polynomial of $|\lambda|$ as
$|\lambda|\to\infty$, uniformly with respect to
$t\in[0,T]$.

By Theorem~\ref{thmrudolf} (see also \cite{Biolek2025}) and the chain
rule, for $j\in\mathbb N_0$ and $0\le \tau<t\le T$,
$$
\left|\partial_\lambda^j
\left[(t-\tau)^{\beta-1}
E_{\beta,\beta}\big(-a^2\lambda^4(t-\tau)^\beta\big)\right]\right|
\le C_{j,T}(1+|\lambda|)^{3j}(t-\tau)^{\beta-1}.
$$
On compact $\lambda$-intervals, this bound gives smooth dependence
of the integral operator in \eqref{eq:volterra_r} in the operator
norm on $C[0,T]$. The inhomogeneous term is also smooth in $\lambda$
as a $C[0,T]$-valued function by \eqref{eq:uas_explicit} and
$h\in SC(T)$. The Picard argument above gives invertibility after
the term involving $r$ is moved to the left-hand side. Smoothness
of the inverse then gives smooth dependence of $r(\lambda,\cdot)$
on $\lambda$.

Differentiating \eqref{eq:volterra_r} $m$ times, the only term on
the right-hand side containing $\partial_\lambda^m r$ is
$$
-\int_0^t (t-\tau)^{\beta-1}
E_{\beta,\beta}\big(-a^2\lambda^4(t-\tau)^\beta\big)
Q(\lambda,\tau)\,\partial_\lambda^m r(\lambda,\tau)\,d\tau.
$$
The remaining terms involve derivatives of the kernel, $Q$,
$\hat h-Q\hat u_{\text{as}}$, and derivatives of $r$ of order below
$m$. By \eqref{eq:uas_explicit}, \eqref{eq:3.13}, and $h\in SC(T)$,
all $\lambda$-derivatives of $\hat h-Q\hat u_{\text{as}}$ are rapidly
decreasing uniformly in $t$. If \eqref{eq:r_asymp} holds for orders
below $m$, the remaining terms are therefore rapidly decreasing
uniformly in $t$, since the derivatives of $Q$ and the integrated
kernel bounds grow at most polynomially in $|\lambda|$.

By \eqref{eq:Q_bound}, \eqref{eq:3.25}, and the choice of $\lambda_0$
above, the displayed integral is bounded in the supremum norm by
$\tfrac12\|\partial_\lambda^m r(\lambda,\cdot)\|_T$ for
$|\lambda|\ge\lambda_0$. This yields \eqref{eq:r_asymp} in that
range. For $|\lambda|\le\lambda_0$, the estimate follows from the
continuity of $\partial_\lambda^m r(\lambda,\cdot)$ as a
$C[0,T]$-valued function. This completes the induction.


\end{proof}

By \eqref{eq:uas_explicit}, \eqref{eq:u_decomposition}, and
Lemma~\ref{lem:r_decay}, each $\partial_\lambda^m\widehat u$
is jointly continuous. By \eqref{eq:uas_explicit}, \eqref{eq:3.13}, and
\eqref{eq:r_asymp}, $(1+|\lambda|)^N
|\partial_\lambda^m\widehat u(\lambda,t)|$ tends to zero as
$|\lambda|\to\infty$, uniformly in $t\in[0,T]$.
Together with uniform continuity on compact sets, this gives
continuity in every Schwartz seminorm, so
$\widehat u\in C([0,T];S(\mathbb R))$.
Applying the inverse Fourier transform and using
Theorem \ref{foure}, we conclude that $u\in SC(T)$.
Since $\widehat h-P\widehat u\in C([0,T];S(\mathbb R))$,
applying the inverse Fourier transform to the integral form of
\eqref{eq:fourier} gives \eqref{eq:direct_problem} and
$u\in SC_\beta(T)$.

\textit{Uniqueness.}
For each fixed $\lambda\in\mathbb{R}$, the Volterra integral 
equation \eqref{eq:volterra_r} has a unique continuous solution 
$r(\lambda,\cdot)\in C[0,T]$. Consequently, by representation 
\eqref{eq:u_decomposition}, the Fourier-transformed problem 
\eqref{eq:fourier} also has a unique solution $\widehat{u}(\lambda,t)$. 
Since the Fourier transform is a continuous automorphism of 
$S(\mathbb{R})$, the uniqueness of the solution 
$u\in SC_\beta(T)$ follows.
This completes the proof of Theorem \ref{to'g'ri masala}.
\end{proof}

\section{Reduction of the Inverse Problem}
\begin{definition}\label{def:solution}
A pair $(u,q)$ is called a solution of the inverse problem \eqref{eq:main}--\eqref{eq:integral} on $[0,t_1]$, $0<t_1\le T$, if $u\in SC_\beta(t_1)$, $q\in C[0,t_1]$, and \eqref{eq:main}--\eqref{eq:integral} hold for $x\in\R$, $0\le t\le t_1$.
\end{definition}
\subsection{Expressing $q(t)$ in Terms of $u$}

To eliminate the unknown coefficient $q(t)$, we multiply equation \eqref{eq:main} by the weight function $\eta(x)$ and integrate with respect to $x$ over $\mathbb{R}$:
\begin{equation}\label{eq:integrated}
\begin{split}
\int_{-\infty}^{+\infty} \eta \Dbeta u \, dx + a^2 \int_{-\infty}^{+\infty} \eta u_{xxxx} \, dx + b(t) \int_{-\infty}^{+\infty} \eta u_{xxx} \, dx \\
+ c(t) \int_{-\infty}^{+\infty} \eta u_{xx} \, dx + d(t) \int_{-\infty}^{+\infty} \eta u_x \, dx + q(t) \int_{-\infty}^{+\infty} \eta u \, dx = \int_{-\infty}^{+\infty} \eta h \, dx.
\end{split}
\end{equation}

Since $\eta(x)$ is independent of $t$, we have:
\[
\int_{-\infty}^{+\infty} \eta \Dbeta u \, dx = \Dbeta \int_{-\infty}^{+\infty} \eta u \, dx = \Dbeta \psi(t).
\]

Then from \eqref{eq:integrated} we obtain the following:
\begin{equation}
\begin{split}
\Dbeta \psi(t) +a^2 \int_{-\infty}^{+\infty} \eta u_{xxxx} \, dx + b(t) \int_{-\infty}^{+\infty} \eta u_{xxx} \, dx \\
+ c(t) \int_{-\infty}^{+\infty} \eta u_{xx} \, dx + d(t) \int_{-\infty}^{+\infty} \eta u_x \, dx  + q(t) \psi(t) = \int_{-\infty}^{+\infty} \eta h \, dx.
\end{split}
\end{equation}

Let us denote $\int_{-\infty}^{+\infty} \eta(x) h(x,t) \, dx=h^*(t)$.

Solving for $q(t)$, we obtain
\begin{equation}\label{eq:p_expression}
\begin{split}
q(t) = \frac{h^*(t)- \Dbeta \psi(t)}{\psi(t)}-\frac{1}{\psi(t)} \bigg[a^2 \int_{-\infty}^{+\infty} \eta u_{xxxx} \, dx + b(t) \int_{-\infty}^{+\infty} \eta u_{xxx} \, dx \\
+ c(t) \int_{-\infty}^{+\infty} \eta u_{xx} \, dx + d(t) \int_{-\infty}^{+\infty} \eta u_x \, dx \bigg].
\end{split}
\end{equation}

Conversely, suppose that $u$ satisfies the differential equation
and the initial condition, with $q$ given by the formula above.
Integrating the equation against $\eta$ gives
$$
(\Dbeta+q(t))
\left(\int_{-\infty}^{+\infty}\eta(x)u(x,t)\,dx-\psi(t)\right)=0.
$$
By the compatibility condition, the expression in parentheses
vanishes at $t=0$. Uniqueness for the scalar fractional equation
then gives the observation condition.

\section{Successive Approximation Method}

Throughout Sections 5 and 6, we assume that
$\varphi \in S(\mathbb{R})$, $h \in SC(T)$,
$\eta \in L^2(\mathbb{R})$, $b,c,d \in C[0,T]$,
and $\psi,\partial_{0t}^{\beta}\psi \in C[0,T]$,
with
\[
\min_{t\in[0,T]}|\psi(t)|>0,\qquad
\int_{-\infty}^{+\infty}\eta(x)\varphi(x)\,dx=\psi(0).
\]

We choose the initial approximation as:

\begin{equation}\label{boshlangichyaqinlashish}
u_0(x,t) = \varphi(x), \quad \forall t \in [0,T].
\end{equation}
\begin{equation}
\begin{split}
q_0(t)={}&\frac{h^*(t)-\Dbeta\psi(t)}{\psi(t)}-\\
&\frac{1}{\psi(t)}\int_{-\infty}^{+\infty}\eta(x)
\bigl[a^2\varphi^{(4)}(x)+b(t)\varphi^{(3)}(x)
+c(t)\varphi''(x)+d(t)\varphi'(x)\bigr]\,dx.
\end{split}
\end{equation}
We solve this problem by using the method of successive approximations.


\subsubsection*{Step 1. Constructing $u_n$.}

For $n\ge 1$, given $u_{n-1}$ and $q_{n-1}$, we solve the following
Cauchy problem
\begin{equation}\label{eq:un+1}
\Dbeta u_{n} + a^2 \frac{\partial^4 u_{n}}{\partial x^4} + b(t) \frac{\partial^3 u_{n}}{\partial x^3} + c(t) \frac{\partial^2 u_{n}}{\partial x^2} + d(t) \frac{\partial u_{n}}{\partial x} = h(x,t) - q_{n-1}(t) u_{n-1}(x,t),
\end{equation}
subject to the initial condition
\begin{equation}\label{IC_n+1}
u_{n}(x,0) = \varphi(x).
\end{equation}
Note that equation \eqref{eq:un+1} is linear with respect to $u_n$. According to Theorem \ref{to'g'ri masala}, the linear Cauchy problem \eqref{eq:un+1}, \eqref{IC_n+1} has a unique solution in $SC_\beta(T)$.

\subsubsection*{Step 2. Determining $q_n$.}
We obtain $q_n$ from \eqref{eq:p_expression} by setting $u=u_n$:
\begin{equation}\label{shsh}
\begin{split}
q_n(t) = \frac{h^*(t)- \Dbeta \psi(t)}{\psi(t)}-\frac{1}{\psi(t)} \bigg[a^2 \int_{-\infty}^{+\infty} \eta u_{nxxxx} \, dx + b(t) \int_{-\infty}^{+\infty} \eta u_{nxxx} \, dx \\
+ c(t) \int_{-\infty}^{+\infty} \eta u_{nxx} \, dx + d(t) \int_{-\infty}^{+\infty} \eta u_{nx} \, dx \bigg].
\end{split}
\end{equation}

\subsection{Estimate for $\|u_n\|^2+\|u_{nxxxx}\|^2$.}
\begin{lemma}\label{lem:local_uniform}
Under the assumptions stated at the beginning of
Section 5, there exist a number $t_1\in(0,T]$ and positive constants, depending only on the prescribed data, such that
\[
\|u_n(\cdot,t)\|^2+\|\partial_x^4u_n(\cdot,t)\|^2\le const,
\qquad |q_n(t)|\le const,
\]
for all $0\le t\le t_1$ and $n\in\N\cup\{0\}$. In particular, the constants are independent of $t$ and $n$.
\end{lemma}

\begin{proof}
Let $s\in(0,T]$ be arbitrary. Multiplying equation
\eqref{eq:un+1} by $2u_n$ and integrating over $\mathbb{R}$,
we obtain
\begin{equation}\label{tenglama2}
\begin{split}
&2\int_{\mathbb{R}}u_n\Dbeta u_n\,dx
+2a^2\int_{\mathbb{R}}u_nu_{nxxxx}\,dx
+2b(t)\int_{\mathbb{R}}u_nu_{nxxx}\,dx\\
&+2c(t)\int_{\mathbb{R}}u_nu_{nxx}\,dx
+2d(t)\int_{\mathbb{R}}u_nu_{nx}\,dx\\
&=2\int_{\mathbb{R}}u_nh\,dx
-2q_{n-1}(t)\int_{\mathbb{R}}u_nu_{n-1}\,dx.
\end{split}
\end{equation}
Using Lemma~\ref{LemmAli} and integration by parts,
we obtain
\begin{equation}\label{tm3}
\Dbeta\|u_n\|^2+2a^2\|u_{nxx}\|^2-2c(t)\|u_{nx}\|^2
\leq\|h\|^2+2\|u_n\|^2+q_{n-1}^2(t)\|u_{n-1}\|^2.
\end{equation}
By integration by parts and Young's inequality, we have
$$
2c(t)\|u_{nx}\|^2\leq 2|c(t)|\|u_n\|\|u_{nxx}\|
\leq a^2\|u_{nxx}\|^2+a^{-2}|c(t)|^2\|u_n\|^2.
$$
Hence, from \eqref{tm3}, for $0\leq t\leq s$, we obtain
\begin{equation}\label{eq24}
\Dbeta\|u_n\|^2\leq\|h\|^2+C_4(s)\|u_n\|^2
+q_{n-1}^2(t)\|u_{n-1}\|^2,
\end{equation}
where $C_4(s)=2+a^{-2}\max_{0\leq\tau\leq s}|c(\tau)|^2$.

Differentiating equation \eqref{eq:un+1} four times
with respect to $x$, multiplying by $2u_{nxxxx}$
and integrating over $\mathbb{R}$, we obtain
\begin{equation}\label{tenglama22}
\begin{split}
&2\int_{\mathbb{R}}u_{nxxxx}\Dbeta u_{nxxxx}\,dx
+2a^2\int_{\mathbb{R}}u_{nxxxx}u_{nxxxxxxxx}\,dx\\
&+2b(t)\int_{\mathbb{R}}u_{nxxxx}u_{nxxxxxxx}\,dx
+2c(t)\int_{\mathbb{R}}u_{nxxxx}u_{nxxxxxx}\,dx\\
&+2d(t)\int_{\mathbb{R}}u_{nxxxx}u_{nxxxxx}\,dx
=2\int_{\mathbb{R}}u_{nxxxx}h_{xxxx}\,dx\\
&-2q_{n-1}(t)\int_{\mathbb{R}}
u_{nxxxx}u_{(n-1)xxxx}\,dx.
\end{split}
\end{equation}
Using Lemma~\ref{LemmAli} and integration by parts,
we obtain
\begin{equation}\label{eq26}
\Dbeta\|u_{nxxxx}\|^2+2a^2\|u_{nxxxxxx}\|^2
-2c(t)\|u_{nxxxxx}\|^2
\leq\|h_{xxxx}\|^2+2\|u_{nxxxx}\|^2
+q_{n-1}^2(t)\|u_{(n-1)xxxx}\|^2.
\end{equation}
Similarly, we have
$$
2c(t)\|u_{nxxxxx}\|^2\leq a^2\|u_{nxxxxxx}\|^2
+a^{-2}|c(t)|^2\|u_{nxxxx}\|^2.
$$
Hence, from \eqref{eq26}, we obtain
\begin{equation}\label{eq27}
\Dbeta\|u_{nxxxx}\|^2
\leq\|h_{xxxx}\|^2+C_4(s)\|u_{nxxxx}\|^2
+q_{n-1}^2(t)\|u_{(n-1)xxxx}\|^2.
\end{equation}

Put $V_n(t)=\|u_n\|^2+\|u_{nxxxx}\|^2$ and
$F(t)=\|h\|^2+\|h_{xxxx}\|^2$.
Adding inequalities \eqref{eq24} and \eqref{eq27},
we obtain
\begin{equation}\label{eq28}
\Dbeta V_n\leq C_4(s)V_n+q_{n-1}^2(t)V_{n-1}+F(t).
\end{equation}

Using formula \eqref{shsh} and the Cauchy--Schwarz
inequality, we obtain
\begin{equation}\label{eq29}
\begin{split}
|q_n(t)|\leq\frac{1}{|\psi(t)|}\Big[
&\|\eta\|\|h\|+|\Dbeta\psi(t)|
+\|\eta\|\big(a^2\|u_{nxxxx}\|\\
&+|b(t)|\|u_{nxxx}\|+|c(t)|\|u_{nxx}\|
+|d(t)|\|u_{nx}\|\big)\Big].
\end{split}
\end{equation}
Since $|\lambda|^{2k}\leq1+\lambda^8$ for $k=1,2,3,4$,
by Plancherel's theorem,
$\|\partial_x^k u_n\|^2\leq V_n(t)$.

For $s\in[0,T]$, let
$\psi_*(s)=\min_{0\leq\tau\leq s}|\psi(\tau)|>0$,
and put
\begin{equation}
\begin{aligned}
\tilde C(s)
&=\frac{\|\eta\|\max_{0\leq\tau\leq s}\|h(\cdot,\tau)\|
+\|\Dbeta\psi\|_{C[0,s]}}{\psi_*(s)},\\
C_{13}(s)
&=\frac{\|\eta\|}{\psi_*(s)}
\left(a^2+\|b\|_{C[0,s]}+\|c\|_{C[0,s]}
+\|d\|_{C[0,s]}\right).
\end{aligned}
\end{equation}
Then, from \eqref{eq29}, for $0\leq t\leq s$, we obtain
\begin{equation}\label{eq31}
|q_n(t)|\leq\tilde C(s)+C_{13}(s)\sqrt{V_n(t)}.
\end{equation}
The same estimate holds for $n=0$ by the definition of $q_0$.

Using \eqref{eq31}, we rewrite \eqref{eq28} as follows:
\begin{equation}\label{eq33}
\Dbeta V_n\leq C_4(s)V_n+
\left(\tilde C(s)+C_{13}(s)\sqrt{V_{n-1}}\right)^2
V_{n-1}+F(t).
\end{equation}

Put $V_0=\|\varphi\|^2+\|\varphi^{(4)}\|^2>0$,
where the positivity follows from the compatibility
condition and $\psi(0)\neq0$. Let
$$
A_0(s)=V_0E_\beta(C_4(s)s^\beta)
+\frac{s^\beta}{\beta}
E_{\beta,\beta}(C_4(s)s^\beta)
\max_{0\leq t\leq s}F(t).
$$
Clearly, $V_0\leq A_0(s)$.
Assuming that
$\max_{0\leq t\leq s}V_{n-1}(t)\leq2A_0(s)$
for some $n\geq1$ and applying the fractional
Gronwall inequality from Lemma~\ref{GRONWALL}
to \eqref{eq33}, we obtain
\begin{equation}
\max_{0\leq t\leq s}V_n(t)\leq A_0(s)+
\frac{2s^\beta}{\beta}E_{\beta,\beta}(C_4(s)s^\beta)
\left(\tilde C(s)+C_{13}(s)\sqrt{2A_0(s)}\right)^2A_0(s).
\end{equation}

We put
$$
G(s)=\frac{2s^\beta}{\beta}
E_{\beta,\beta}(C_4(s)s^\beta)
\left(\tilde C(s)+C_{13}(s)\sqrt{2A_0(s)}\right)^2.
$$
Clearly, $G\in C[0,T]$, $G(0)=0$,
and $G$ is strictly increasing. Choosing
$$
t_1=\max\{s\in[0,T]:G(s)\leq1\}>0,
$$
we obtain by induction
$\max_{0\leq t\leq t_1}V_n(t)\leq2A_0(t_1)$
for all $n\geq0$.

Finally, from \eqref{eq31}, we obtain
\begin{equation}\label{eq:pn_uniform}
\max_{0\leq t\leq t_1}|q_n(t)|
\leq\tilde C(t_1)+C_{13}(t_1)\sqrt{2A_0(t_1)}
=:P_0<\infty,\qquad n\geq0.
\end{equation}
Since $G(s)$ depends only on the data restricted
to $[0,s]$, extending the prescribed data to a larger
time interval cannot decrease $t_1$.

\end{proof}
In what follows, we work on the time interval $t \in [0, t_1]$.

\subsection{Uniform Estimates for Higher-Order Spatial Derivatives}
\begin{lemma}\label{lem:higher_uniform}
Let $t_1$ be as in Lemma~\ref{lem:local_uniform}. For each $k\in\N\cup\{0\}$, there exists a constant $M(k)>0$ such that
\[
\left\|\frac{\partial^k u_n(\cdot,t)}{\partial x^k}\right\|^2\le M(k),
\qquad 0\le t\le t_1,\quad n\in\N\cup\{0\}.
\]
The constant $M(k)$ is independent of $t$ and $n$.
\end{lemma}
\begin{proof}
We now show that for every integer $k \ge 5$, there exists a constant $M^*(k) > 0$ independent of $n$ such that $\scnorm{u_n}_k^2 = \left\|\frac{\partial^k u_n}{\partial x^k}\right\|^2 \le M^*(k)$ for all $t \in [0, t_1]$ and $n \in \N$.

Differentiating equation \eqref{eq:un+1} $k$ times with respect to $x$, multiplying by $2\frac{\partial^k u_n}{\partial x^k}$, and integrating over $\mathbb{R}$, we get
\begin{equation}
\begin{split}
2\int_{-\infty}^{+\infty}\frac{\partial^k u_n}{\partial x^k}\Dbeta \frac{\partial^k u_n}{\partial x^k}\,dx
&+ 2a^2\int_{-\infty}^{+\infty}\frac{\partial^{k+4}u_n }{\partial x^{k+4}}{\frac{\partial^k u_n}{\partial x^k }}\,dx
+ 2b(t)\int_{-\infty}^{+\infty}\frac{\partial^{k+3}u_n }{\partial x^{k+3}}{\frac{\partial^k u_n}{\partial x^k }}\,dx \\
&+ 2c(t)\int_{-\infty}^{+\infty}\frac{\partial^{k+2}u_n }{\partial x^{k+2}}{\frac{\partial^k u_n}{\partial x^k }}\,dx
+ 2d(t)\int_{-\infty}^{+\infty}\frac{\partial^{k+1}u_n }{\partial x^{k+1}}{\frac{\partial^k u_n}{\partial x^k }}\,dx \\
&= 2\int_{-\infty}^{+\infty}\frac{\partial^{k}h(x,t) }{\partial x^{k}}{\frac{\partial^k u_n}{\partial x^k }}\,dx
- 2q_{n-1}(t)\int_{-\infty}^{+\infty}\frac{\partial^{k}u_{n-1} }{\partial x^{k}}{\frac{\partial^k u_n}{\partial x^k }}\,dx.
\end{split}
\end{equation}
Estimating the left-hand side via Lemma \ref{LemmAli} and integration by parts, we have
\[
2\int_{-\infty}^{+\infty}\frac{\partial^k u_n}{\partial x^k}\Dbeta \frac{\partial^k u_n}{\partial x^k}\,dx \geq \Dbeta \scnorm{u_n}_k^2, \qquad
2a^2\int_{-\infty}^{+\infty}\frac{\partial^{k+4} u_n}{\partial x^{k+4}}\frac{\partial^k u_n}{\partial x^k}\,dx = 2a^2\scnorm{u_n}^2_{k+2},
\]
\[
2b(t)\int_{-\infty}^{+\infty}\frac{\partial^{k+3} u_n}{\partial x^{k+3}}\frac{\partial^k u_n}{\partial x^k}\,dx = 0, \qquad
2d(t)\int_{-\infty}^{+\infty}\frac{\partial^{k+1}u_n}{\partial x^{k+1}}\frac{\partial^k u_n}{\partial x^k}\,dx = 0,
\]
and, by Young's inequality,
$$
2|c(t)|\left|\int_{\mathbb{R}}
\frac{\partial^{k+2}u_n}{\partial x^{k+2}}
\frac{\partial^k u_n}{\partial x^k}\,dx\right|
\leq a^2\scnorm{u_n}_{k+2}^2
+a^{-2}|c(t)|^2\scnorm{u_n}_k^2.
$$
For the right-hand side, using Cauchy-Schwarz and the uniform bound $|q_{n-1}(t)| \le P_0$ from \eqref{eq:pn_uniform}, we find
\[
\left|2\int_{-\infty}^{+\infty}\frac{\partial^k h}{\partial x^k}\frac{\partial^k u_n}{\partial x^k}\,dx\right| \leq \scnorm{h}^2_{k} + \scnorm{u_n}^2_k,
\]
\[
\left|2q_{n-1}(t)\int_{-\infty}^{+\infty}\frac{\partial^{k}u_{n-1} }{\partial x^{k}}{\frac{\partial^k u_n}{\partial x^k }}\,dx\right| \le P_0 \left(\scnorm{u_n}_k^2 + \scnorm{u_{n-1}}_k^2\right).
\]

Combining the above estimates, we obtain
\begin{equation}\label{eq:higher_deriv_diff}
\Dbeta\scnorm{u_n}_k^2\leq C_{16}\scnorm{u_n}_k^2
+P_0\scnorm{u_{n-1}}_k^2+\scnorm{h}_k^2,
\end{equation}
where $C_{16}=C_4(t_1)+P_0$.


Applying the fractional Gronwall inequality (Lemma \ref{GRONWALL}) to \eqref{eq:higher_deriv_diff} on $[0, t_1]$ gives
\begin{equation}\label{eq:higher_deriv_rec}
\begin{split}
\scnorm{u_n(\cdot,t)}_k^2 &\le \scnorm{\varphi}_k^2 E_\beta(C_{16} t_1^\beta) + \frac{t_1^\beta}{\beta} E_{\beta,\beta}(C_{16} t_1^\beta) \max_{0\le t\le t_1}\scnorm{h(\cdot,t)}_k^2 \\
&\quad + P_0 \Gamma(\beta) E_{\beta,\beta}(C_{16} t_1^\beta) I_{0t}^\beta \scnorm{u_{n-1}(\cdot,t)}_k^2 \\
&=: \widetilde{a}_k + \widetilde{b} I_{0t}^\beta \scnorm{u_{n-1}(\cdot,t)}_k^2.
\end{split}
\end{equation}
Now, applying Lemma \ref{yangi lemma1} to the recursive inequality \eqref{eq:higher_deriv_rec} with $g_n(t) = \scnorm{u_n(\cdot,t)}_k^2$ and $g_0(t) = \scnorm{\varphi}_k^2$, we deduce that for all $n \in \N$ and $t \in [0, t_1]$:
\begin{equation}\label{eq:higher_deriv_bound}
\begin{split}
\scnorm{u_n(\cdot,t)}_k^2 &\le \widetilde{a}_k \sum_{i=0}^{n-1} \frac{\widetilde{b}^i t^{i\beta}}{\Gamma(i\beta+1)} + \widetilde{b}^n I_{0t}^{n\beta}\left(\scnorm{\varphi}_k^2\right) \\
&= \widetilde{a}_k \sum_{i=0}^{n-1} \frac{(\widetilde{b} t^\beta)^i}{\Gamma(i\beta+1)} + \scnorm{\varphi}_k^2 \frac{(\widetilde{b} t^\beta)^n}{\Gamma(n\beta+1)} \\
&\le \left(\widetilde{a}_k + \scnorm{\varphi}_k^2\right) E_\beta(\widetilde{b} t_1^\beta) =: M^*(k) < \infty.
\end{split}
\end{equation}
Thus, $\left\|\frac{\partial^k u_n(\cdot,t)}{\partial x^k}\right\|^2 \le M^*(k)$ holds uniformly for all $n \ge 0$ and $t \in [0, t_1]$.
\end{proof}

 \subsection{Estimate for $\int\limits_{-\infty}^{+\infty} x^{2m} u^2_n dx$.}
 \begin{lemma}\label{lem:weighted_uniform}
Let $t_1$ be as in Lemma~\ref{lem:local_uniform}. For every $m\in\N$, there exists a positive constant $M_1(m)$, independent of $t$ and $n$, such that
\[
\int_{\R}(1+x^2)^m u_n^2(x,t)\,dx\le M_1(m),
\qquad 0\le t\le t_1,\quad n\in\N\cup\{0\}.
\]
Consequently, $\int_{\R}x^{2m}u_n^2(x,t)\,dx\le M_1(m)$ on the same interval.
\end{lemma}
\begin{proof}
 We do this in a similar way as in the case of previous estimates. Without loss of generality, we suppose $m\geq 2$. So, we multiply each term of the equation by $2 x^{2m} u_n $ and integrate with respect to $x$ in $\mathbb R$.
\begin{equation}\label{ESTx^2m}
\begin{split}
2\int\limits_{-\infty}^{+\infty} x^{2m} u_n \partial^\beta _{0t} u_n dx+2a^2\int\limits_{-\infty}^{+\infty} x^{2m} u_n u_{nxxxx}dx+2b(t)\int\limits_{-\infty}^{+\infty} x^{2m} u_n u_{nxxx}dx+2c(t)\int\limits_{-\infty}^{+\infty} x^{2m} u_n u_{nxx}dx
+ \\
2d(t)\int\limits_{-\infty}^{+\infty} x^{2m} u_n u_{nx}dx=2\int\limits_{-\infty}^{+\infty} x^{2m} u_n h(x,t)dx-2q_{n-1}(t)\int\limits_{-\infty}^{+\infty} x^{2m} u_n u_{n-1}dx.
\end{split}
\end{equation}

For the first term on the right-hand side of
\eqref{ESTx^2m}, we have
\begin{equation}
\left|2\int_{\R}x^{2m}u_nh\,dx\right|
\leq\int_{\R}x^{4m}h^2\,dx+\|u_n\|^2.
\end{equation}
The right-hand side is uniformly bounded by
Lemma~\ref{lem:local_uniform} and the assumptions on $h$.

According to Lemma~\ref{LemmAli}, we have
\begin{equation}
2\int_{\R}x^{2m}u_n\Dbeta u_n\,dx
\geq\Dbeta\int_{\R}x^{2m}u_n^2\,dx.
\end{equation}
Successive integration by parts yields
\begin{equation}
\begin{split}
2a^2\int_{\R}x^{2m}u_nu_{nxxxx}\,dx
&=2a^2m(2m-1)(2m-2)(2m-3)
\int_{\R}x^{2m-4}u_n^2\,dx\\
&-8a^2m(2m-1)\int_{\R}x^{2m-2}u_{nx}^2\,dx
+2a^2\int_{\R}x^{2m}u_{nxx}^2\,dx.
\end{split}
\end{equation}
Similarly,
\begin{equation}
\begin{split}
2b(t)\int_{\R}x^{2m}u_nu_{nxxx}\,dx
&=-2m(2m-1)(2m-2)b(t)\int_{\R}x^{2m-3}u_n^2\,dx\\
&+6mb(t)\int_{\R}x^{2m-1}u_{nx}^2\,dx,
\end{split}
\end{equation}
\begin{equation}
2c(t)\int_{\R}x^{2m}u_nu_{nxx}\,dx
=-2c(t)\int_{\R}x^{2m}u_{nx}^2\,dx
+2m(2m-1)c(t)\int_{\R}x^{2m-2}u_n^2\,dx,
\end{equation}
\begin{equation}
2d(t)\int_{\R}x^{2m}u_nu_{nx}\,dx
=-2md(t)\int_{\R}x^{2m-1}u_n^2\,dx.
\end{equation}

For $v\in S(\R)$ and $\sigma>0$, integration by parts
and Young's inequality yield
\begin{equation}
\begin{split}
\int_{\R}x^{2m}v_x^2\,dx
&=-\int_{\R}x^{2m}vv_{xx}\,dx
+m(2m-1)\int_{\R}x^{2m-2}v^2\,dx\\
&\leq\sigma\int_{\R}x^{2m}v_{xx}^2\,dx
+C(m,\sigma)\int_{\R}(1+x^{2m})v^2\,dx.
\end{split}
\end{equation}
Since $|x|^k\leq1+x^{2m}$ for $0\leq k\leq2m$, we have
$$
\left|\int_{\R}x^kv_x^2\,dx\right|
\leq\|v_x\|^2+\int_{\R}x^{2m}v_x^2\,dx,
$$
and
$$
\left|\int_{\R}x^kv^2\,dx\right|
\leq\|v\|^2+\int_{\R}x^{2m}v^2\,dx.
$$

Put $W_n(t)=\int_{\R}x^{2m}u_n^2\,dx$.
Using \eqref{eq:pn_uniform}, we obtain
$$
2|q_{n-1}(t)|
\left|\int_{\R}x^{2m}u_nu_{n-1}\,dx\right|
\leq P_0(W_n+W_{n-1}).
$$
Taking into account the above estimates,
Lemma~\ref{lem:higher_uniform}, and choosing $\sigma$
sufficiently small, from \eqref{ESTx^2m} we obtain
\begin{equation}\label{BAHO}
\Dbeta W_n\leq M_5(m)W_n+P_0W_{n-1}+M_7(m),
\end{equation}
where $M_5(m)$ and $M_7(m)$ are positive constants
independent of $t$ and $n$.

Applying the fractional Gronwall inequality from
Lemma~\ref{GRONWALL} to \eqref{BAHO} on $[0,t_1]$,
we obtain
$$
W_n(t)\leq M_8+M_9 I_{0t}^\beta W_{n-1}(t),
$$
where
$$
M_8=W_0E_\beta(M_5t_1^\beta)
+\frac{M_7t_1^\beta}{\beta}E_{\beta,\beta}(M_5t_1^\beta),
$$
$M_9=P_0\Gamma(\beta)E_{\beta,\beta}(M_5t_1^\beta)$
and $W_0=\int_{\R}x^{2m}\varphi^2\,dx$.

Applying Lemma~\ref{yangi lemma1}, we obtain
$$
W_n(t)\leq M_8E_\beta(M_9t_1^\beta)
+W_0\frac{M_9^nt_1^{n\beta}}{\Gamma(n\beta+1)}
\leq (M_8+W_0)E_\beta(M_9t_1^\beta).
$$
Thus, $W_n(t)$ is uniformly bounded for every $m\geq2$.
Since $x^2\leq1+x^4$, the case $m=1$ follows
from the case $m=2$ and Lemma~\ref{lem:local_uniform}.
Finally, using $(1+x^2)^m\leq2^{m-1}(1+x^{2m})$,
we obtain the desired estimate.

Combining Lemmas~\ref{lem:higher_uniform}
and \ref{Lemm_yakupov} with the above estimates,
we obtain uniform bounds for
$\int_{\R}x^{2m}|\partial_x^ku_n|^2\,dx$
for every $m,k\in\N\cup\{0\}$.
The uniform bounds for the remaining semi-norms
\eqref{yarim norma} follow from equation \eqref{eq:un+1}
and estimate \eqref{eq:pn_uniform}.

\end{proof}

\section{Convergence Analysis}
Now, to complete the proof of the theorem, we should show that $\{u_n\}$ is a Cauchy sequence for each of the above semi-norms \eqref{yarim norma}. 
We introduce the following differences between successive iterations
\[
\omega_n(x,t) = u_n(x,t) - u_{n-1}(x,t), \quad n \ge 1,
\]
\[
l_n(t) = q_n(t) - q_{n-1}(t).
\]
Then for $n\geq 2$ we have the following equation for $\omega_n$
\begin{equation}\label{difference}
\Dbeta \omega_{n} + a^2 \frac{\partial^4 \omega_{n}}{\partial x^4} + b(t) \frac{\partial^3 \omega_{n}}{\partial x^3} + c(t) \frac{\partial^2 \omega_{n}}{\partial x^2} + d(t) \frac{\partial \omega_{n}}{\partial x} =- q_{n-1}(t)\omega_{n-1}-l_{n-1}(t) u_{n-2}(x,t),
\end{equation}
Now, firstly we multiply equation \eqref{difference} by $2\omega_n$ and integrate over $\mathbb{R}$.
\begin{equation}
\begin{split}
    \label{eq:diffmult}
2\int\limits_{-\infty }^{+\infty }\omega_{n}\Dbeta \omega_{n}dx + 2a^2 \int\limits_{-\infty }^{+\infty }\frac{\partial^4 \omega_{n}}{\partial x^4}\omega_{n}dx + 2b(t) \int\limits_{-\infty }^{+\infty }\frac{\partial^3 \omega_{n}}{\partial x^3}\omega_{n}dx + 2c(t) \int\limits_{-\infty }^{+\infty }\frac{\partial^2 \omega_{n}}{\partial x^2}\omega_{n}dx + \\2d(t) \int\limits_{-\infty }^{+\infty }\frac{\partial \omega_{n}}{\partial x}\omega_{n}dx =-2\int\limits_{-\infty }^{+\infty } q_{n-1}\omega_{n-1}\omega_{n}dx-2\int\limits_{-\infty }^{+\infty }l_{n-1} u_{n-2}(x,t)\omega_{n}dx,
\end{split}
\end{equation}
First, we estimate the terms on the left-hand side of the equality
\begin{equation}
2\int\limits_{-\infty }^{+\infty }\omega_{n}\Dbeta \omega_{n}dx\geq \Dbeta\|\omega_n\|^2, 
\end{equation}
\begin{equation}
\left|2a^2 \int\limits_{-\infty }^{+\infty }\frac{\partial^4 \omega_{n}}{\partial x^4}\omega_{n}dx\right|= 2a^2\| \omega_{nxx}\|^2,
\end{equation}

\begin{equation}
\left|2c(t)\int_{\mathbb{R}}\omega_{nxx}\omega_n\,dx\right|
\leq 2|c(t)|\|\omega_{nx}\|^2
\leq a^2\|\omega_{nxx}\|^2+a^{-2}|c(t)|^2\|\omega_n\|^2.
\end{equation}

Now we estimate the terms on the right-hand side of the equality
\begin{equation}\label{eq57}
\left| \int\limits_{-\infty}^{+\infty}{{q}_{n-1}}{{{\omega }_{n-1}}{{\omega }_{n}}dx} \right|\le C_{19}\int\limits_{-\infty}^{+\infty}{\left| {{\omega }_{n-1}} \right|\cdot \left| {{\omega }_{n}} \right|dx\le }
 C_{20}\left[ {{\left\| {{\omega }_{n}} \right\|}^{2}}+\left\| \omega _{n-1} \right\|^2 \right].\end{equation} 
 \begin{equation} \label{eq58}
\left|\int\limits_{-\infty }^{+\infty }l_{n-1} u_{n-2}(x,t)\omega_{n}dx\right|\leq |l_{n-1}| \|u_{n-2}\| \|\omega_n\|.
\end{equation}
By the representation formula \ref{shsh}, using the same estimates as in the derivation of \ref{eq31}, we obtain 
\begin{equation}\label{eq59}
|l_n(t)| = |q_n(t) - q_{n-1}(t)| \leq C\left(\|\frac{\partial^4\omega_n}{\partial x^4}\| + \|\omega_{n}(t)\|\right), \ n\geq 1.
\end{equation}
We have $\|u_{n-2}\|\leq Const$.
Using these estimates, inequality \eqref{eq58} for $n\geq 2$ can be rewritten as follows
\begin{equation}\label{eq60}
\left|\int\limits_{-\infty }^{+\infty }l_{n-1}(t) u_{n-2}(x,t)\omega_{n}(x,t)dx\right|\leq C\left(\|\frac{\partial^4\omega_{n-1}}{\partial x^4}\| + \|\omega_{n-1}(t)\|\right)
\|\omega_n\|.
\end{equation}
Combining the above estimates, we obtain
\begin{equation}\label{eq61}
\partial _{0t}^{\beta }{{\left\| {{\omega }_{n}} \right\|}^{2}}\le C_{21}\left[ {{\left\| {{\omega }_{n}} \right\|}^{2}}+{{\left\| {{\omega }_{n-1}} \right\|}^{2}} \right]+C_{22}\left(\|\frac{\partial^4\omega_{n-1}}{\partial x^4}\| + \|\omega_{n-1}(t)\|\right)
\|\omega_n\|.
\end{equation}

Now, secondly, we take the fourth-order derivative with respect to x of equation \eqref{difference},then multiply by $2\frac{\partial^4\omega_n}{\partial x^4}$ and integrate over $\mathbb{R}$.
\begin{equation}
\begin{split}
    \label{eq:diffmult4}
2\int\limits_{-\infty }^{+\infty }\frac{\partial^4\omega_n}{\partial x^4}\Dbeta \frac{\partial^4\omega_n}{\partial x^4}dx + 2a^2 \int\limits_{-\infty }^{+\infty }\frac{\partial^8 \omega_{n}}{\partial x^8}\frac{\partial^4\omega_n}{\partial x^4}dx + 2b(t) \int\limits_{-\infty }^{+\infty }\frac{\partial^7 \omega_{n}}{\partial x^7}\frac{\partial^4\omega_n}{\partial x^4}dx + 2c(t) \int\limits_{-\infty }^{+\infty }\frac{\partial^6 \omega_{n}}{\partial x^6}\frac{\partial^4\omega_n}{\partial x^4}dx + \\2d(t) \int\limits_{-\infty }^{+\infty }\frac{\partial^5 \omega_{n}}{\partial x^5}\frac{\partial^4\omega_n}{\partial x^4}dx =-2\int\limits_{-\infty }^{+\infty } q_{n-1}\frac{\partial^4\omega_{n-1}}{\partial x^4}\frac{\partial^4\omega_n}{\partial x^4}dx-2\int\limits_{-\infty }^{+\infty }l_{n-1} \frac{\partial^4u_{n-2}}{\partial x^4}\frac{\partial^4\omega_n}{\partial x^4}dx,
\end{split}
\end{equation}
First, we estimate the terms on the left-hand side of the equality.
\begin{equation}
2\int\limits_{-\infty }^{+\infty }\frac{\partial^4\omega_n}{\partial x^4}\Dbeta \frac{\partial^4\omega_n}{\partial x^4}dx\geq \Dbeta\left\|\frac{\partial^4\omega_n}{\partial x^4}\right\|^2, 
\end{equation}
\begin{equation}
\left|2a^2 \int\limits_{-\infty }^{+\infty }\frac{\partial^8 \omega_{n}}{\partial x^8}\frac{\partial^4\omega_n}{\partial x^4}dx\right|= 2a^2\| \frac{\partial^6\omega_n}{\partial x^6}\|^2,
\end{equation}

\begin{equation}
\left|2c(t)\int_{\mathbb{R}}
\partial_x^6\omega_n\,\partial_x^4\omega_n\,dx\right|
\leq 2|c(t)|\|\partial_x^5\omega_n\|^2
\leq a^2\|\partial_x^6\omega_n\|^2
+a^{-2}|c(t)|^2\|\partial_x^4\omega_n\|^2.
\end{equation}

Using the uniform bounds from Lemma~\ref{lem:local_uniform}
and estimate \eqref{eq59}, we obtain

\begin{equation}\label{eq66}
\partial _{0t}^{\beta }{{\left\| {\frac{\partial^4\omega_n}{\partial x^4}} \right\|}^{2}}\le C_{23}\left[ {{\left\| {\frac{\partial^4\omega_n}{\partial x^4}} \right\|}^{2}}+{{\left\| {\frac{\partial^4\omega_{n-1}}{\partial x^4}} \right\|}^{2}} \right]+C_{24}\left(\|\frac{\partial^4\omega_{n-1}}{\partial x^4}\| + \|\omega_{n-1}(t)\|\right)
\|\frac{\partial^4\omega_n}{\partial x^4}\|.
\end{equation}
Adding inequalities \eqref{eq61} and \eqref{eq66} and by $(a+b)^2\le 2(a^2+b^2)$ we can easily obtain the following
\begin{equation}
\partial _{0t}^{\beta }\left({{\left\| {{\omega }_{n}} \right\|}^{2}}+{{\left\| {\frac{\partial^4\omega_n}{\partial x^4}} \right\|}^{2}}\right)\le C_{25}\left[\left({{\left\| {{\omega }_{n}} \right\|}^{2}}+{{\left\| {\frac{\partial^4\omega_n}{\partial x^4}} \right\|}^{2}}\right)+\left({{\left\| {{\omega }_{n-1}} \right\|}^{2}}+{{\left\| {\frac{\partial^4\omega_{n-1}}{\partial x^4}} \right\|}^{2}}\right)\right].
\end{equation}
If we introduce the notation
$U_n=\left({{\left\| {{\omega }_{n}} \right\|}^{2}}+{{\left\| {\frac{\partial^4\omega_n}{\partial x^4}} \right\|}^{2}}\right)$, we obtain the following inequality
\begin{equation}
\Dbeta U_n\le \widetilde{C}[U_n+U_{n-1}], \ n\geq2,
\end{equation}
Applying Gronwall's inequality from Lemma \ref{GRONWALL} to the last inequality yields
\begin{equation}
U_n \leq U_n(0) E_\beta(\widetilde{C}t^\beta) + \widetilde{C} \Gamma(\beta) E_{\beta,\beta}(\widetilde{C}T^\beta) I^\beta_{0t}U_{n-1} = K I^\beta_{0t}U_{n-1},
\end{equation}
where we utilized the initial condition $\omega_n(x,0) = u_n(x,0) - u_{n-1}(x,0) = 0 $ we can get $U_n(0)=0$, $n\geq 1$.

Consequently, by virtue of Lemma \ref{yangi lemma1}, we arrive at the following relation:
\begin{equation}
U_n \leq K^{n-1} I_{0t}^{(n-1)\beta}U_1.
\end{equation}

By Lemma~\ref{lem:local_uniform}, $U_1(t)\le C_0$ on $[0,t_1]$.
Hence
\begin{equation}
\label{eq:omega_bound}
U_n \leq K^{n-1} C_0 \frac{T^{(n-1)\beta}}{\Gamma\left((n-1)\beta+1\right)}.
\end{equation}

Next, we establish that the sequence $\{u_n\}$ is a Cauchy sequence with respect to the norm $\|\cdot\|$. Direct evaluation shows that
\begin{equation}
\|u_{n+l}(x,t) - u_n(x,t)\| = \left\| \sum_{k=n+1}^{n+l} \omega_k(x,t) \right\| \leq \sum_{k=n+1}^{n+l} \|\omega_k(x,t)\| \leq C \sum_{k=n+1}^{n+l} \frac{(K T^\beta)^{\frac{k-1}{2}}}{\sqrt{\Gamma((k-1)\beta+1)}}.
\end{equation}

It is well-established that the infinite series 
\begin{equation*}
\sum_{k=1}^{\infty} \frac{(K T^\beta)^{\frac{k-1}{2}}}{\sqrt{\Gamma((k-1)\beta+1)}},
\end{equation*}
is convergent. Therefore, according to the Cauchy criterion, for any $\varepsilon > 0$, there exists an integer $N$ such that for all $n \geq N$,
\begin{equation*}
\sum_{k=n+1}^{\infty} \|\omega_k(x,t)\| < \varepsilon,
\end{equation*}
which immediately implies that
\begin{equation*}
\|u_{n+l}(x,t) - u_n(x,t)\| < \varepsilon.
\end{equation*}
This confirms that $\{u_n(x,t)\}$ forms a Cauchy sequence in the space $C([0,t_1]; L^2(\mathbb{R}))$.

Furthermore, by virtue of \eqref{eq59} and by above estimates, for the sequence $\{q_n(t)\}$ we have
\begin{equation}\label{eq:cauchy_p}
\begin{split}
\max_{0 \le t \le t_1} |q_{n+l}(t) - q_n(t)| &\leq \sum_{k=n+1}^{n+l} \max_{0 \le t \le t_1} |l_k(t)| \\
&\leq C \sqrt{2C_0} \sum_{k=n+1}^{n+l} \frac{(K t_1^\beta)^{\frac{k-1}{2}}}{\sqrt{\Gamma((k-1)\beta+1)}}.
\end{split}
\end{equation}

By Stirling's asymptotic formula, the series$\sum_{k=1}^{\infty}
\frac{(Kt_1^\beta)^{(k-1)/2}}
{\sqrt{\Gamma((k-1)\beta+1)}}
$
is convergent. Therefore, $\{q_n(t)\}$ is a
Cauchy sequence in the Banach space $C[0,t_1]$
and converges uniformly on $[0,t_1]$ to a limit
function $q(t)\in C[0,t_1]$.

Now we show that the sequence $\{u_n\}$ is a
Cauchy sequence with respect to all the semi-norms \eqref{yarim norma}.

For every positive integer $j$, we choose
$N>j$. According to Lemma \ref{lem:higher_uniform} and the
interpolation inequality for derivatives,
we have
\[
\left\|
\frac{\partial^j(u_{n+l}-u_n)}{\partial x^j}
\right\|\leq
\left\|
\frac{\partial^N(u_{n+l}-u_n)}{\partial x^N}
\right\|^{j/N}
\|u_{n+l}-u_n\|^{1-j/N}\leq
\left(2\sqrt{M(N)}\right)^{j/N}
\|u_{n+l}-u_n\|^{1-j/N}.
\]
Since
\[
\max_{0\leq t\leq t_1}
\|u_{n+l}(\cdot,t)-u_n(\cdot,t)\|
\longrightarrow 0
\]
as $n\to\infty$, uniformly with respect to
$l\in\mathbb{N}$, we obtain
\[
\max_{0\leq t\leq t_1}
\left\|
\frac{\partial^j(u_{n+l}-u_n)}{\partial x^j}
\right\|
\longrightarrow 0.
\]
Thus, the sequence $\{u_n\}$ is a Cauchy
sequence in all spatial derivative norms.

Now we establish convergence in the weighted
norms. Using the Cauchy--Schwarz inequality
and Lemma \ref{lem:weighted_uniform}, we obtain
\[
\int_{-\infty}^{+\infty}(1+x^2)^m
(u_{n+l}-u_n)^2\,dx\leq
\|u_{n+l}-u_n\|
\left(
\int_{-\infty}^{+\infty}(1+x^2)^{2m}
(u_{n+l}-u_n)^2\,dx
\right)^{1/2}\leq 2\sqrt{M_1(2m)}
\|u_{n+l}-u_n\|.
\]
Consequently,
\[
\max_{0\leq t\leq t_1}
\int_{-\infty}^{+\infty}(1+x^2)^m
(u_{n+l}-u_n)^2\,dx
\longrightarrow 0
\]
as $n\to\infty$, uniformly with respect to
$l\in\mathbb N$.

Moreover, by integration by parts and the
Leibniz formula, we have
\begin{equation*}
\begin{aligned}
\int_{-\infty}^{+\infty}x^{2m}
\left(
\frac{\partial^j(u_{n+l}-u_n)}{\partial x^j}
\right)^2 dx=(-1)^j\int_{-\infty}^{+\infty}(u_{n+l}-u_n)
\frac{\partial^j}{\partial x^j}
\left(
x^{2m}
\frac{\partial^j(u_{n+l}-u_n)}{\partial x^j}
\right)dx\\
\leq
\sum_{r=0}^{\min(j,2m)}C_{m,j,r}
\left\|x^{2m-r}(u_{n+l}-u_n)\right\|
\left\|
\frac{\partial^{2j-r}(u_{n+l}-u_n)}
{\partial x^{2j-r}}
\right\|.
\end{aligned}
\end{equation*}
By the preceding estimates, the right-hand
side tends to zero uniformly with respect
to $t\in[0,t_1]$ and $l\in\mathbb N$.

By completeness of $SC(t_1)$, there exists $u\in SC(t_1)$ such that
$u_n\to u$ in $SC(t_1)$.






Since $u_n\to u$ in $SC(t_1)$ and $q_n\to q$ in $C[0,t_1]$,
\eqref{eq:un+1} implies that $\Dbeta u_n$ converges in $SC(t_1)$.
Passing to the limit in $u_n-\varphi=I_{0t}^{\beta}\Dbeta u_n$
and applying $\Dbeta$, we identify this limit as $\Dbeta u$.
Thus $u_n\to u$ in $SC_\beta(t_1)$, and \eqref{eq:un+1} yields
\eqref{eq:main} in the limit.

Passing to the limit in \eqref{shsh}, we obtain
formula \eqref{eq:p_expression} for the limit functions $u$
and $q$.

Integrating equation (1.1) against $\eta(x)$
and using formula \eqref{eq:p_expression}, we have
\[
\partial_{0t}^{\beta}
\left(
\int_{-\infty}^{+\infty}\eta(x)u(x,t)\,dx-\psi(t)
\right)+q(t)\left(\int_{-\infty}^{+\infty}\eta(x)u(x,t)\,dx-\psi(t)
\right)=0.
\]
Taking into account the compatibility condition
$\int_{-\infty}^{+\infty}\eta(x)\varphi(x)\,dx=\psi(0)
$
and the uniqueness of the solution of the
corresponding scalar fractional Cauchy problem,
we obtain
$
\int_{-\infty}^{+\infty}\eta(x)u(x,t)\,dx=\psi(t).
$

Thus, the pair $(u,q)$ is a solution of the
inverse problem (1.1)--(1.3) on $[0,t_1]$.
This completes the proof of local existence.
\section{Stability Estimate}
\begin{theorem}[Stability]\label{thm:stability}
Let $(u_1, q_1)$ and $(u_2, q_2)$ be two solutions in $SC_\beta(T) \times C[0,T]$ of the inverse problem \eqref{eq:main}--\eqref{eq:integral} corresponding to two sets of admissible data $(\varphi_1, h_1, \psi_1)$ and $(\varphi_2, h_2, \psi_2)$, respectively, with $\min_{0\le t\le T}|\psi_i(t)| \ge \psi_0 > 0$ ($i=1,2$) and with the same $a,\beta,b,c,d,\eta$. Then there exists a constant $C_S > 0$, depending only on $a, \beta, T, \psi_0, M, \|\eta\|$, and the norms of $b, c, d$, such that

\begin{equation}\label{eq:stability_est}
\begin{aligned}
&\|u_1-u_2\|_{C([0,T];H^4(\mathbb R))}
 +\|q_1-q_2\|_{C[0,T]}\\
&\quad\le C_S\Bigl(
 \|\varphi_1-\varphi_2\|_{H^4(\mathbb R)}
 +\|h_1-h_2\|_{C([0,T];H^4(\mathbb R))}
 +\|\Dbeta(\psi_1-\psi_2)\|_{C[0,T]}
 \Bigr).
\end{aligned}
\end{equation}

\end{theorem}

Here $M>0$ is a constant such that $
\max_{i=1,2}
\left(
\|q_i\|_{C[0,T]}+
\|u_i\|_{C([0,T];H^4)}
\right)\leq M.
$
\begin{proof}
Let $w = u_1 - u_2$, $l = q_1 - q_2$, $\widetilde{\varphi} = \varphi_1 - \varphi_2$, $\widetilde{h} = h_1 - h_2$, and $\widetilde{\psi} = \psi_1 - \psi_2$. Then $(w, l)$ satisfies
\begin{equation}\label{eq:stab_pde}
\Dbeta w + a^2 w_{xxxx} + b(t) w_{xxx} + c(t) w_{xx} + d(t) w_x = \widetilde{h} - q_1(t) w - l(t) u_2,
\end{equation}
with $w(x,0) = \widetilde{\varphi}(x)$. 

Multiplying \eqref{eq:p_expression} for each solution by $\psi_i$
and subtracting, we use
$\psi_1q_1-\psi_2q_2=\psi_1l+q_2\widetilde{\psi}$.
Since $|\psi_1|\ge\psi_0$ and $|q_2|\le M$, we obtain by
Cauchy--Schwarz and interpolation
\begin{equation}\label{eq:stab_q}
|l(t)| \le K_2 \left( \|w(\cdot,t)\| + \|w_{xxxx}(\cdot,t)\| + \|\widetilde{h}(\cdot,t)\| + |\widetilde{\psi}(t)| + |\Dbeta \widetilde{\psi}(t)| \right).
\end{equation}
Performing the same $L^2$ and $\partial_x^4 L^2$ energy estimates on \eqref{eq:stab_pde} as in Section 5 and substituting \eqref{eq:stab_q}, we obtain for $W(t) := \|w(\cdot,t)\|^2 + \|w_{xxxx}(\cdot,t)\|^2$:
\[
\Dbeta W(t) \le K_3 W(t) + K_4 \left( \|\widetilde{h}(\cdot,t)\|^2 + \|\widetilde{h}_{xxxx}(\cdot,t)\|^2 + |\widetilde{\psi}(t)|^2 + |\Dbeta \widetilde{\psi}(t)|^2 \right).
\]

Applying Lemma~\ref{GRONWALL}, we obtain, for $0\le t\le T$,
$$
\begin{aligned}
W(t)\le{}&
E_\beta(K_3T^\beta)
\bigl(\|\widetilde{\varphi}\|^2+
      \|\widetilde{\varphi}^{(4)}\|^2\bigr)\\
&+\frac{K_4T^\beta}{\beta}E_{\beta,\beta}(K_3T^\beta)
\max_{0\le\tau\le T}\Bigl(
  \|\widetilde{h}(\cdot,\tau)\|^2
  +\|\widetilde{h}_{xxxx}(\cdot,\tau)\|^2\\
&\hspace{11em}
  +|\widetilde{\psi}(\tau)|^2
  +|\Dbeta\widetilde{\psi}(\tau)|^2
\Bigr).
\end{aligned}
$$

The compatibility conditions imply
$\widetilde{\psi}(0)=\int_{-\infty}^{+\infty}
\eta(x)\widetilde{\varphi}(x)\,dx$.
Using the Cauchy--Schwarz inequality and the identity
$\widetilde{\psi}-\widetilde{\psi}(0)
=I_{0t}^{\beta}\Dbeta\widetilde{\psi}$, we obtain
$$
\|\widetilde{\psi}\|_{C[0,T]}
\le \|\eta\|\,\|\widetilde{\varphi}\|
+\frac{T^\beta}{\Gamma(1+\beta)}
 \|\Dbeta\widetilde{\psi}\|_{C[0,T]}.
$$

By Plancherel's theorem, $\|v\|_{H^4(\mathbb R)}$ is equivalent to
$(\|v\|^2+\|\partial_x^4v\|^2)^{1/2}$. In particular,
$W(t)^{1/2}$ is equivalent to $\|w(\cdot,t)\|_{H^4(\mathbb R)}$.
Taking square roots in the Gronwall estimate for $W(t)$ and then
taking the supremum over $t\in[0,T]$, we obtain, using the bound
for $\widetilde{\psi}$ above,
$$
\begin{aligned}
\|w\|_{C([0,T];H^4(\mathbb R))}
\le C\bigl(&\|\widetilde{\varphi}\|_{H^4(\mathbb R)}
+\|\widetilde{h}\|_{C([0,T];H^4(\mathbb R))}\\
&+\|\Dbeta\widetilde{\psi}\|_{C[0,T]}\bigr).
\end{aligned}
$$

Taking the supremum in \eqref{eq:stab_q} and using the same norm
equivalence gives
$$
\begin{aligned}
\|l\|_{C[0,T]}
\le C\bigl(&\|w\|_{C([0,T];H^4(\mathbb R))}
+\|\widetilde{h}\|_{C([0,T];L^2(\mathbb R))}\\
&+\|\widetilde{\psi}\|_{C[0,T]}
+\|\Dbeta\widetilde{\psi}\|_{C[0,T]}\bigr).
\end{aligned}
$$
Substituting the bounds for $w$ and $\widetilde{\psi}$ into this
inequality and adding the estimates for $w$ and $l$, we obtain
\eqref{eq:stability_est}.


\end{proof}
\begin{remark}
    The uniqueness of the solution follows from the stability estimate.
\end{remark}

We summarize our main existence and uniqueness result in the following theorem.

\begin{theorem}\label{thm:main}
Assume that the following conditions hold:
\begin{itemize}
    \item $\varphi(x) \in S(\mathbb{R})$, $h(x,t) \in SC(T)$, $\eta(x) \in L^2(\mathbb{R})$, 
    \item $\psi(t) \in C[0,T]$, $\psi(t) \neq 0$ on $[0,T]$, $\Dbeta \psi \in C[0,T]$, and $\int_{-\infty}^{+\infty}\eta(x)\varphi(x)\,dx = \psi(0)$,
    \item $b(t), c(t), d(t) \in C[0,T]$.
\end{itemize}
Then there exists $t_1 \in (0, T]$ such that the inverse problem \eqref{eq:main}--\eqref{eq:integral} possesses a unique solution $(u,q)$ on $[0, t_1]$ satisfying $u \in SC_\beta(t_1)$ and $q \in C[0, t_1]$. Moreover, the successive approximations $(u_n, q_n)$ defined by \eqref{boshlangichyaqinlashish} -- \eqref{shsh} converge to this solution:
\[
u_n \to u \quad \text{in } SC_\beta(t_1), \qquad q_n \to q \quad \text{in } C[0,t_1].
\]
\end{theorem}

\section[An Example Demonstrating the Impossibility of Global Continuation of the Solution]{An Example Demonstrating the Impossibility of Global\\ Continuation of the Solution}
\label{sec:global_blowup}

\begingroup
\emergencystretch=3em

In the preceding sections, we established the local existence and
uniqueness of the solution to the inverse problem. The following
example demonstrates that, under the given assumptions, a local
solution cannot always be extended to arbitrarily large times.
In particular, finite-time blow-up may occur even when the
integral observation function is a nonzero constant.

\medskip
\begin{proposition}\label{prop:blowup}
For every $0<\beta<1$, there exist functions
$\varphi,h,\eta\in S(\mathbb R)$ and
$\psi(t)\equiv 3\sqrt{\pi}>0$ such that
the inverse problem
\begin{equation}
\label{eq:blowup_pde}
\begin{cases}
\Dbeta u(x,t)+\partial_x^4u(x,t)+q(t)u(x,t)=h(x),
     & x\in\mathbb R,\quad t>0,\\[2mm]
u(x,0)=\varphi(x), & x\in\mathbb R,\\[2mm]
\displaystyle\int_{-\infty}^{+\infty}\eta(x)u(x,t)\,dx=\psi(t),
     & t\geq0,
\end{cases}
\end{equation}
admits a local solution $(u,q)$ for which there exists a finite
time $0<T_*<\infty$ such that
\begin{equation}
\label{eq:blowup_limit}
\lim_{t\uparrow T_*}\|u(\cdot,t)\|_{L^2(\mathbb R)}=+\infty,
\qquad
\lim_{t\uparrow T_*}q(t)=-\infty.
\end{equation}
Consequently, this solution cannot be globally continued
beyond $T_*$ within the prescribed regularity class.
\end{proposition}
\medskip
\begin{proof}
We divide the proof into several steps.

\smallskip
\noindent\textbf{1. Choice of the prescribed functions.}
Consider the following Gaussian function: \ $f(x)=e^{-x^2/2}.$
Its fourth derivative is given by \ 
$
g(x):=f^{(4)}(x)
   =(x^4-6x^2+3)e^{-x^2/2}.
$
We define the initial function, the source term, and the
weight function by
\begin{align}
\label{eq:blowup_data}
\varphi(x)&=f(x)+g(x)
=(x^4-6x^2+4)e^{-x^2/2},\\
h(x)&=f^{(8)}(x)=(x^8-28x^6+210x^4-420x^2+105)e^{-x^2/2},\\
\eta(x)&=(1-2x^2)e^{-x^2/2},
\qquad \psi(t)\equiv3\sqrt{\pi}.
\end{align}
Since all these functions are products of polynomials and
Gaussian functions: \ 
$
\varphi,h,\eta\in S(\mathbb R).
$

We now verify the following two integral identities:
\begin{equation}
\label{eq:blowup_orthogonal}
\int_{-\infty}^{+\infty}\eta(x)f(x)\,dx=0,
\qquad
\int_{-\infty}^{+\infty}\eta(x)g(x)\,dx=3\sqrt{\pi}.
\end{equation}
The first identity follows from \ 
$
\int_{-\infty}^{+\infty}(1-2x^2)e^{-x^2}\,dx
=0.
$
To establish the second identity, we use the formula
\[
\int_{-\infty}^{+\infty}x^{2j}e^{-x^2}\,dx
=\sqrt{\pi}\,\frac{(2j-1)!!}{2^j}.
\]
Indeed,
\begin{align*}
\int_{-\infty}^{+\infty}\eta(x)g(x)\,dx
&=\int_{-\infty}^{+\infty}
(-2x^6+13x^4-12x^2+3)e^{-x^2}\,dx=3\sqrt{\pi}.
\end{align*}
In particular,
$\int_{-\infty}^{+\infty}\eta(x)\varphi(x)\,dx=\psi(0)$,
so the compatibility condition is also satisfied.

\smallskip
\noindent\textbf{2. Construction of a solution in a special form.}
Consider the following scalar fractional Riccati problem:
\begin{equation}
\label{eq:blowup_riccati}
\Dbeta w(t)=w^2(t),
\qquad w(0)=1.
\end{equation}
We now set
\begin{equation}
\label{eq:blowup_ansatz}
u(x,t)=w(t)f(x)+g(x),
\qquad q(t)=-w(t).
\end{equation}
Using $g=f^{(4)}$ and \eqref{eq:blowup_riccati},
we obtain
\begin{align*}
\Dbeta u(x,t)&=w^2(t)f(x),\\
\partial_x^4u(x,t)&=w(t)g(x)+g^{(4)}(x),\\
q(t)u(x,t)&=-w^2(t)f(x)-w(t)g(x).
\end{align*}
Adding these expressions yields
\[
\Dbeta u+\partial_x^4u+qu
=g^{(4)}(x)=f^{(8)}(x)=h(x).
\]
Moreover,
$u(x,0)=f(x)+g(x)=\varphi(x)$.
By \eqref{eq:blowup_orthogonal}, we have
\[
\int_{-\infty}^{+\infty}\eta(x)u(x,t)\,dx
=w(t)\underbrace{\int_{-\infty}^{+\infty}\eta f\,dx}_{=0}
+\underbrace{\int_{-\infty}^{+\infty}\eta g\,dx}_{=3\sqrt{\pi}}
=\psi(t).
\]
Therefore, the pair defined by \eqref{eq:blowup_ansatz}
is a local solution of the inverse problem
\eqref{eq:blowup_pde}.

\smallskip
\noindent\textbf{3. Finite-time blow-up of the scalar solution.}
The finite-time blow-up for problem \eqref{eq:blowup_riccati}
was established in \cite{blowup}. For completeness, we give
a short proof. 

Equation \eqref{eq:blowup_riccati} is equivalent to the
following Volterra integral equation:
\begin{equation}
\label{eq:blowup_volterra}
w(t)=1+\frac1{\Gamma(\beta)}
\int_0^t(t-s)^{\beta-1}w^2(s)\,ds.
\end{equation}
Since the mapping $w\mapsto w^2$ is locally Lipschitz continuous, the initial value problem admits a unique maximal local solution.


The Picard iterates of \eqref{eq:blowup_volterra}, starting
with $w_0(t)=1$, satisfy $1\leq w_j\leq w_{j+1}\leq w$
and are nondecreasing in $t$, since $I_{0t}^\beta$ preserves
nonnegative nondecreasing functions.
By dominated convergence and uniqueness, $w_j(t)\to w(t)$
on the maximal interval of existence. Hence, $w(t)$ is
positive and nondecreasing.


 Let $t_k$ denote the first time at which $w(t_k)=2^k$,
 with $t_0=0$. Such times exist. Indeed, if the solution
 is global, then \eqref{eq:blowup_volterra} implies
 \[
 w(t)\geq1+\frac{t^\beta}{\Gamma(\beta+1)}
 \longrightarrow+\infty
 \quad (t\to+\infty).
 \]
 
If the maximal existence interval $[0,T_*)$ is finite,
then by Proposition 1 in \cite{blowup},
we have $w(t)\to+\infty$ as $t\uparrow T_*$.

 Since $w$ is nondecreasing, for $t\geq t_k$ we obtain
 \begin{align*}
 w(t)
 &\geq\frac1{\Gamma(\beta)}
 \int_{t_k}^t(t-s)^{\beta-1}w^2(s)\,ds\geq\frac{2^{2k}}{\Gamma(\beta+1)}
 (t-t_k)^\beta.
 \end{align*}
Consequently, the time required to reach the next
level $2^{k+1}$ satisfies
\begin{equation}
\label{eq:blowup_time_increment}
t_{k+1}-t_k
\leq\bigl(2^{1-k}\Gamma(\beta+1)\bigr)^{1/\beta}.
\end{equation}
Since $w(t_k)=2^k$ and $w$ is continuous on $[0,T_*)$,
we have $t_k\uparrow T_*$. So, summing the preceding inequalities gives

\begin{equation}
\label{eq:blowup_time_bound}
T_*
=\sum_{k=0}^{\infty}(t_{k+1}-t_k)
\leq
\frac{\bigl(2\Gamma(\beta+1)\bigr)^{1/\beta}}
{1-2^{-1/\beta}}<\infty.
\end{equation}
Here,
$T_*=\lim_{k\to\infty}t_k$ is the maximal existence time.
Since $w(t_k)=2^k\to\infty$ and $w$ is nondecreasing,
we conclude that
\[
\lim_{t\uparrow T_*}w(t)=+\infty.
\]

Thus, the maximal existence time $T_*$ is finite.
By \eqref{eq:blowup_ansatz}, it follows that
\[
q(t)=-w(t)\longrightarrow-\infty
\qquad (t\uparrow T_*).
\]
Furthermore, since $f\not\equiv0$, the reverse triangle
inequality gives
\[
\|u(\cdot,t)\|_{L^2(\mathbb R)}
\geq w(t)\|f\|_{L^2(\mathbb R)}
-\|g\|_{L^2(\mathbb R)}
\longrightarrow+\infty.
\]
Thus, \eqref{eq:blowup_limit} is proved.
\end{proof}
\endgroup

\section{Conclusion}

 In this paper, we investigated the inverse problem of recovering a time-dependent potential coefficient $q(t)$ together with the solution $u(x,t)$ of a generalized time-fractional Kuramoto--Sivashinsky type equation under a weighted integral overdetermination condition. The linear direct problem with continuous time-dependent coefficients was solved by the Fourier transform and a Volterra integral equation.

Using successive approximations, fractional energy inequalities, and interpolation in the Schwartz space, we established local existence in $SC_\beta(t_1)\times C[0,t_1]$. Uniqueness and a stability estimate in the $H^4$ and coefficient norms were proved on every common interval of existence under the stated bounds. The constructed blow-up example demonstrates that a nonzero weighted observation does not, in general, ensure global existence.

\end{document}